\documentclass[11pt,a4paper]{article}
\usepackage[margin=27mm]{geometry}
\usepackage{amsmath,amssymb,amsthm,mathtools,booktabs}
\usepackage{iftex}
\ifPDFTeX
  \usepackage[T1]{fontenc}
  \usepackage{lmodern}
\else
  \usepackage{fontspec}
\fi
\usepackage{xcolor}
\usepackage[hidelinks,unicode,hyperfootnotes=false]{hyperref}
\hypersetup{pdftitle={The Erdős–Nešetřil conjecture for graphs of maximum degree four},
 pdfauthor={Qiankun Liu, Shaohui Wang, Zehui Shao}}
\newtheorem{theorem}{Theorem}
\newtheorem{corollary}{Corollary}
\newtheorem{conjecture}{Conjecture}
\newtheorem{lemma}{Lemma}
\newtheorem{claim}{Claim}
\newcommand{\wt}{\operatorname{wt}}
\newcommand{\sci}{\chi'_s}
\begin{document}
\begin{center}
{\LARGE\bfseries{The Erd\H{o}s--Ne\v{s}et\v{r}il conjecture\\[2pt] for graphs of maximum degree four}\par}
\vspace{1.1em}
{\large Qiankun Liu$^{\mathrm a}$\qquad Shaohui Wang$^{\mathrm b}$\qquad
{Zehui Shao$^{\mathrm c,*}$}\par}
\end{center}
\begingroup
\renewcommand{\thefootnote}{}
\footnotetext{\hspace*{-1.8em}$^{\mathrm a}$\enspace Department of Mathematics, University of Mississippi, Oxford, MS 38677, USA.\\
\hspace*{1.2em}\href{mailto:qliu5@go.olemiss.edu}{\texttt{qliu5@go.olemiss.edu}} (Q.~Liu)\\[2pt]
$^{\mathrm b}$\enspace Department of Mathematics, {Louisiana Christian University, Pineville, LA 71359, USA.}\\
\hspace*{1.2em}{\href{mailto:shaohui.wang@lcuniversity.edu}{\texttt{shaohui.wang@lcuniversity.edu, shaohuiwang@yahoo.com}}} (S.~Wang)\\[2pt]
{$^{\mathrm c}$\enspace Institute of Computing Science and Technology, Guangzhou University, Guangzhou 510006, China.}\\
\hspace*{1.2em}{\href{mailto:zshao@gzhu.edu.cn}{\texttt{zshao@gzhu.edu.cn}} (Z.~Shao)}\\[2pt]
$^{*}$\enspace Corresponding author{, Zehui Shao}.}
\endgroup

\begin{abstract}
Let $q\ge6$ be an integer. We prove that a graph $H$ with $\Delta(H)\le3q-6$ is $2q$-colorable
if $\sum_{v\in Q}(3q-d_H(v))^{-1}\le20/11$ for every clique $Q$ of $H$ whose vertices have degree
at least $2q$. In particular, when $q=10$, a graph $H$ with $\Delta(H)\le24$ is $20$-colorable
if $\sum_{v\in Q}(d_H(v)-14)\le109$ for every clique $Q$ whose vertices have degree at least $20$.
For $H=L(G)^2$, where $G$ is a $4$-regular simple graph, we prove that this sum is at
most $108$ and that the bound is sharp. As a consequence, we establish the sharp bound
$\sci(G)\le20$ for every simple graph $G$ with $\Delta(G)\le4$, {as predicted by} the Erd\H{o}s--Ne\v{s}et\v{r}il
conjecture for maximum degree four.
\end{abstract}


\section{Introduction}\label{sec:1}
All graphs in this paper are finite, simple and undirected. For a graph $G$, we write $V(G)$
and $E(G)$ for its vertex set and edge set. The open and closed neighborhoods of a vertex $v$
are $N_G(v)$ and $N_G[v]$, respectively. We put $d_G(v)=|N_G(v)|$ and denote the maximum and
minimum degrees by $\Delta(G)$ and $\delta(G)$. For $X\subseteq V(G)$, let $G[X]$ be the subgraph induced by
$X$, and let $G-X=G[V(G)\setminus X]$. The chromatic number of $G$ is denoted by $\chi(G)$.

The line graph $L(G)$ of a graph $G$ has vertex set $E(G)$, where two vertices are adjacent
if and only if the corresponding edges of $G$ share an endpoint. The square of a graph
$F$, denoted by $F^2$, is the graph with vertex set $V(F)$ in which two distinct vertices are
adjacent if and only if their distance in $F$ is at most two. Two distinct edges of $G$ are said
to \emph{conflict} if their distance in $L(G)$ is at most two. A set of pairwise nonconflicting edges
is called an \emph{induced matching}. A \emph{strong edge-coloring} of $G$ is an edge-coloring in which
each color class forms an induced matching. The minimum number of colors required for
a strong edge-coloring of $G$ is called the \emph{strong chromatic index} of $G$, denoted by $\sci(G)$.
A strong edge-coloring of $G$ is equivalent to a proper vertex-coloring of $H=L(G)^2$, {so}
$\sci(G)=\chi(H)=\chi(L(G)^2)$. A set of pairwise conflicting edges of $G$, corresponding to
a clique in $H$, is called a \emph{strong clique} of $G$. Throughout this paper, conflicts between edges
of any subset of $E(G)$ are always determined in the entire graph $G$.

The notion of strong edge-coloring was introduced by Fouquet and Jolivet~\cite{fj}. Let
$G$ be a graph of maximum degree $\Delta$. Since each edge of $G$ conflicts with at most
$2(\Delta-1)+2(\Delta-1)^2=2\Delta^2-2\Delta$ other edges, a straightforward greedy coloring
argument yields $\sci(G)\le2\Delta^2-2\Delta+1$. The first asymptotic improvement on this bound was
obtained by Molloy and Reed~\cite{mr}, who proved that there exists an absolute constant $\varepsilon>0$
such that $\sci(G)\le(2-\varepsilon)\Delta^2$ for all sufficiently large $\Delta$.
{Hurley, de Joannis de Verclos and Kang~\cite{hjk}
later improved the bound to $1.772\Delta^2$ in this range.}

Considerable attention has also been devoted to determining sharp upper bounds for
graphs of small maximum degree. Andersen~\cite{andersen} and, independently, Hor\'ak, Qing and
Trotter~\cite{hqt} proved that $\sci(G)\le10$ for every subcubic graph $G$, and this bound is best
possible. For graphs of maximum degree four, the greedy bound gives $\sci(G)\le25$. Hor\'ak~\cite{horak}
improved this bound to $23$, and Cranston~\cite{cranston} subsequently reduced it to $22$. In 2018, Huang,
Santana and Yu~\cite{hsy} further improved the upper bound to $21$, bringing it within one color of
the conjectured optimal bound.

In 1985, Erd\H{o}s and Ne\v{s}et\v{r}il proposed the following conjecture, which predicts a sharp
upper bound on the strong chromatic index in terms of the maximum degree. We state the
conjecture for simple graphs, following~\cite{hsy}.

\begin{conjecture}[Erd\H{o}s--Ne\v{s}et\v{r}il]\label{conj:1}
Every graph $G$ of maximum degree $\Delta$ satisfies
\[
\sci(G)\le
\begin{cases}
5\Delta^2/4, & \text{if $\Delta$ is even},\\
(5\Delta^2-2\Delta+1)/4, & \text{if $\Delta$ is odd}.
\end{cases}
\]
\end{conjecture}

{Garcia, Lidick\'y and Methuku~\cite{glm} have announced a proof for all sufficiently large $\Delta$.}
For $\Delta=4$, Conjecture~\ref{conj:1} predicts that $\sci(G)\le20$.
{In a recent preprint, Wu and Peng~\cite{wp} give a proof of this bound. They use a
reciprocal weight bound of $8/5$ and structural reductions in a minimal counterexample.
Our approach is to bound the weight of a strong clique directly in every $4$-regular simple graph.}
We first establish a weighted clique criterion for vertex-coloring arbitrary graphs.

\begin{theorem}\label{thm:1}
Let $q\ge6$ be an integer and let $H$ be a graph with $\Delta(H)\le3q-6$.
Set $T_q(H)=\{v\in V(H):d_H(v)\ge2q\}$. If every clique $Q$ of $H[T_q(H)]$ satisfies
$\sum_{v\in Q}\frac{1}{3q-d_H(v)}\le\frac{20}{11}$, then $\chi(H)\le2q$.
\end{theorem}

Taking $q=10$ in Theorem~\ref{thm:1} and bounding the reciprocal weights by linear functions
yields the following corollary.

\begin{corollary}\label{cor:1}
Let $H$ be a graph with $\Delta(H)\le24$. If every clique $Q$ of $H[T_{10}(H)]$ satisfies
$\sum_{v\in Q}(d_H(v)-14)\le109$, then $\chi(H)\le20$.
\end{corollary}

For squares of line graphs of $4$-regular simple graphs, we establish the following sharp
bound.

\begin{theorem}\label{thm:2}
Let $G$ be a $4$-regular simple graph and let $H=L(G)^2$. Every clique $Q$ of
$H[T_{10}(H)]$ satisfies $\sum_{e\in Q}(d_H(e)-14)\le108$. The bound is sharp.
\end{theorem}

{In the example attaining $108$ in Theorem~\ref{thm:2}, the clique $Q$ contains nine
vertices of degree $20$ and six of degree $23$ in $H$. For $q=10$, their reciprocal weights
sum to $9/10+6/7=123/70$. This exceeds the threshold $8/5$ in the criterion of Wu and
Peng~\cite{wp} but is below $20/11$.}

Combining Corollary~\ref{cor:1} and Theorem~\ref{thm:2}, we {obtain the bound in} Conjecture~\ref{conj:1} for maximum degree
four.

\begin{theorem}\label{thm:3}
Every simple graph $G$ with $\Delta(G)\le4$ satisfies $\sci(G)\le20$. The bound is sharp.
\end{theorem}

Section~\ref{sec:2} contains the proofs of Theorem~\ref{thm:1} and Corollary~\ref{cor:1}. Section~\ref{sec:3} is devoted to
the proofs of Theorems~\ref{thm:2} and~\ref{thm:3}. {We conclude with a sharp bound on the number of edges in a strong clique that each conflict with at least $20$ other edges of $G$ (Corollary~\ref{cor:2}).}

\section{Proofs of Theorem~\ref{thm:1} and Corollary~\ref{cor:1}}\label{sec:2}
We adapt the partition method of Kostochka, Rabern and Stiebitz~\cite[Lemmas~2.1 and~2.2]{krs}
by first maximizing the number of components of odd order.

\begin{proof}[Proof of Theorem~\ref{thm:1}]
Suppose, to the contrary, that $\chi(H)>2q$. Let $F$ be an induced
subgraph of $H$ of minimum order with $\chi(F)>2q$. By minimality, $\chi(F-v)\le 2q$ for every
$v\in V(F)$. If $d_F(v)<2q$ for some $v$, a proper $2q$-coloring of $F-v$ would extend to $F$.
{It follows that} $2q\le d_F(v)\le d_H(v)\le 3q-6$ for every $v\in V(F)$. In particular, $V(F)\subseteq T_q(H)$. We
consider adjacency in $F$ and use degrees in $H$ to compute weights.

For $h\in V(F)$, consider a tuple $P=(h,V_1,\ldots,V_q)$, where $(V_1,\ldots,V_q)$ is an ordered
partition of $V(F)\setminus\{h\}$ into sets inducing bipartite subgraphs of $F$. We call $P$ a \emph{partition
with omitted vertex $h$}. Such a partition exists for every $h$, since the color classes of a proper
$2q$-coloring of $F-h$ can be grouped into $q$ pairs.

Let $o(P)$ be the total number of components of odd order in $F[V_1],\ldots,F[V_q]$, including
isolated vertices, and let $e(P)=\sum_{i=1}^q |E(F[V_i])|$. Among all choices of $h$ and all corresponding
partitions $P$, choose one that maximizes $o(P)$ and, subject to this, minimizes $e(P)$. We
call any partition attaining both optima an \emph{optimal partition}.

For every such partition, optimal or otherwise, we have $|N_F(h)\cap V_i|\ge 2$ for each
$i\in\{1,\ldots,q\}$. Indeed, if $h$ has at most one neighbor in $V_i$, then $F[V_i\cup\{h\}]$ is bipartite.
Coloring the $q$ parts with disjoint pairs of colors would give a proper $2q$-coloring of $F$, a
contradiction. We call $V_i$ \emph{tight} if $|N_F(h)\cap V_i|=2$.

We first show that, for every tight part $V_i$ of an optimal partition $P$, the component $C$ of
$F[V_i\cup\{h\}]$ containing $h$ is an induced odd cycle. Since $F[V_i]$ is bipartite and $\chi(F)>2q$,
the graph $C$ must be nonbipartite. {The} two neighbors of $h$ in $V_i$ must belong to
the same component of $F[V_i]$. Otherwise, the bipartitions of the two components could be
chosen independently so that both neighbors of $h$ receive the same color, yielding a proper
$2$-coloring of $C${, so} $C-h$ is connected.

Since $C-h$ is bipartite, every odd cycle of $C$ contains $h$. Suppose that $C$ contains a
vertex of degree at least three. Choose such a vertex $y$ minimizing its distance from $h$ in $C$,
and let $R$ be a shortest path from $h$ to $y$ in $C$. By the choice of $y$, every internal vertex
of $R$ has degree two in $C$. {Since} $d_C(h)=2$, every cycle containing $h$ must
contain the first edge of $R$ and {therefore} the entire path $R$. It follows that every odd cycle of $C$
contains $y$. Therefore, $C-y$ is bipartite.

Let $P'$ be the partition obtained from $P$ by replacing $V_i$ with $(V_i\cup\{h\})\setminus\{y\}$ and taking $y$
as the new omitted vertex, while leaving all other parts unchanged. Since $C-y$ is bipartite,
$P'$ is a valid partition.

Observe that $C-h$ is connected and $|V(C-h)|=|V(C-y)|$. If $C-h$ has even order,
it contributes nothing to $o(P)$. If $C-h$ has odd order, then $C-y$ also has odd order and
{therefore} contains at least one component of odd order. Since all other components remain
unchanged, we have $o(P')\ge o(P)$. By the maximality of $o(P)$, equality must hold. However,
$e(P')=e(P)+2-d_C(y)<e(P)$, contradicting the optimality of $P$.

Consequently, $\Delta(C)\le 2$. Since $C$ is connected and nonbipartite, it is an odd cycle.
{As} $C$ is a component of the induced subgraph $F[V_i\cup\{h\}]$, it is an induced odd
cycle of $F$.

It follows that $C-h$ is a path of even order. For every $y\in V(C)\setminus\{h\}$, replacing $V_i$ with
$(V_i\cup\{h\})\setminus\{y\}$ and taking $y$ as the new omitted vertex replaces $C-h$ with $C-y$. Since
both are paths of the same even order, this operation preserves both $o(P)$ and $e(P)$. {The}
resulting partition is also optimal. We call this operation a \emph{switch}.

We use these switches to construct a rooted tree $T$. Start with an optimal partition
$P_0=(h_0,V_1^0,\ldots,V_q^0)$. Assign a distinct label to each component of the graphs $F[V_i^0]$,
$1\le i\le q$, that is a path of even order. Each label remains associated with its original part
index, although the vertex set of the path carrying it may change.

Take $h_0$ as the root of $T$ and set $P_{h_0}=P_0$. For each vertex $x$ of $F$ reached in the
construction, we retain one optimal partition $P_x$ with omitted vertex $x$. We process each
retained partition exactly once, as follows.

Consider a tight part of $P_x$. The two neighbors of $x$ in this part are the endpoints of a
path component of even order. Adding $x$ to this path produces an induced odd cycle. We
say that $x$ \emph{visits} the label $S$ of this path. If $S$ has already been visited anywhere in the
construction, we record the visit and proceed to the next tight part.

On the first visit to $S$, let $C_S$ denote the resulting odd cycle. Add $S$ as a child of $x$ in
$T$, and make the vertices of $V(C_S)\setminus\{x\}$ the children of $S$. For each such vertex $y$, start
from $P_x$ and perform a switch to obtain an optimal partition $P_y$ with omitted vertex $y$. In
$P_y$, the path $C_S-y$ inherits the label $S$. All other components and their labels remain
unchanged. Retain each $P_y$ for subsequent processing. We always return to $P_x$ before
considering another tight part of $P_x$.

Before its first visit, a labeled path retains its initial vertex set in every partition
constructed so far. Indeed, the only way to change this set or to make one of its vertices
the omitted vertex is to switch along the path itself{, so} each first visit adds a new label
and previously unreached vertices of $F$ to $T$. This proves that $T$ is a tree and that the
construction terminates, since $F$ is finite.

Let $U$ be the set of vertices of $F$ appearing in $T$, and let $\mathcal S$ be the set of visited labels.
For each $S\in\mathcal S$, let $m_S=|V(C_S)|$. Since each label $S$ has exactly $m_S-1$ children and
every vertex of $U\setminus\{h_0\}$ is a child of exactly one label, we obtain $|U|=1+\sum_{S\in\mathcal S}(m_S-1)$.

We now examine how the labeled paths vary among the retained partitions. For each
such partition $P$ and each $S\in\mathcal S$, let $R_S(P)$ denote the path labeled $S$ in $P$.

\begin{claim}\label{cl:1}
If $P$ and $P'$ are retained partitions, then $|V(R_S(P))\setminus V(R_S(P'))|\le 1$ for each
$S\in\mathcal S$. {Also,} $\bigcup_{S\in\mathcal S} V(R_S(P_x))=U\setminus\{x\}$ for every $x\in U$.
\end{claim}

\begin{proof}[Proof of Claim~\ref{cl:1}]
Fix $S\in\mathcal S$, and let $x$ be its first visitor. By the construction of $T$, we
have $R_S(P_z)=C_S-x$ for every $z\in U$ outside the subtree rooted at $S$. For each child $y$ of
$S$, we have $R_S(P_z)=C_S-y$ for every $z\in U$ belonging to the subtree rooted at $y$, since
subsequent visits to $S$ generate no further switches.

{Each} path carrying $S$ is obtained from $C_S$ by deleting one vertex, which proves the
first assertion.

To prove the second assertion, observe that the children of each label $S$ are precisely the
vertices of the path carrying $S$ in the initial partition $P_0$. Since every vertex of $U\setminus\{h_0\}$ is a
child of exactly one label, we have $\bigcup_{S\in\mathcal S}V(R_S(P_0))=U\setminus\{h_0\}$. Each switch exchanges the
omitted vertex with a vertex of the corresponding labeled path, leaving all other components
unchanged. The second assertion follows by induction on the distance from the root.
\end{proof}

Observe that all components whose labels are never visited, as well as all initially unlabeled
components, remain unchanged throughout the construction.

Fix a label $S\in\mathcal S$ and write $C_S=t_0t_1\cdots t_{m-1}t_0$, where $m=m_S$ and $t_0$ is the first visitor
of $S$. Throughout the following argument, all subscripts are taken modulo $m$. For each
$i\in\{0,1,\ldots,m-1\}$, let $D_i$ be the set of visitors $x$ of $S$ for which $R_S(P_x)=C_S-t_i$. By
Claim~\ref{cl:1} and the construction of $T$, the sets $D_0,D_1,\ldots,D_{m-1}$ form a partition of the set
of all visitors of $S$.

We have $t_0\in D_0$ by definition. For $i\ne 0$, the switch from $t_0$ to $t_i$ leaves the part carrying
$S$ tight, so $t_i\in D_i$ as well. If $x\in D_i$, then all vertices of $C_S$ except $t_i$ lie on $R_S(P_x)$ and
{therefore} are distinct from the omitted vertex $x$. {It follows that} $D_i\cap V(C_S)=\{t_i\}$. For every $x\in D_i$,
the only neighbors of $x$ in the part containing $R_S(P_x)$ are the two endpoints $t_{i-1}$ and $t_{i+1}$
of this path.

\begin{claim}\label{cl:2}
For every $i\in\{0,1,\ldots,m-1\}$, the set $D_i\cup D_{i+1}$ induces a clique in $F$.
\end{claim}

\begin{proof}[Proof of Claim~\ref{cl:2}]
Let $j$ be the part index associated with $S$. We first observe that if $z$
visits $S$, then in $P_z$ the vertex $z$ has no neighbor in any component of the $j$th part other
than $R_S(P_z)$.

Let $S'\in\mathcal S\setminus\{S\}$ be another label associated with the $j$th part. By Claim~\ref{cl:1}, for
every retained partition $P$, we have $|N_F(z)\cap V(R_{S'}(P))|\le |V(R_{S'}(P))\setminus V(R_{S'}(P_z))|\le 1$.
{Also,} $z$ has no neighbor in any unchanged component of the $j$th part. {Therefore,} in
every retained partition, $z$ has at most one neighbor in each component of the $j$th part other
than the path carrying $S$, and every such component adjacent to $z$ is a path of even order.

Suppose, to the contrary, that the assertion is false. {Then} there exist
two distinct nonadjacent vertices $h\in D_i$ and $z\in D_i\cup D_{i+1}$ for some $i$. Let $V_j$ be the part
of $P_h$ containing the path $R_S(P_h)=C_S-t_i$. Since $h$ is adjacent to $t_{i+1}$, we have $z\ne t_{i+1}$.
Together with $D_k\cap V(C_S)=\{t_k\}$ for every $k$, this implies that $z\notin V(R_S(P_h))$.

On the path $R=C_S-\{t_i,t_{i+1}\}$, the only neighbor of $h$ is $t_{i-1}$. Similarly,
\[
 N_F(z)\cap V(R)=
 \begin{cases}
 \{t_{i-1}\},&\text{if }z\in D_i,\\
 \{t_{i+2}\},&\text{if }z\in D_{i+1}.
 \end{cases}
\]
These equalities also hold when $m=3$, in which case $R$ consists of a single vertex and
$t_{i-1}=t_{i+2}$.

Since $z$ has a neighbor in $R_S(P_h)$ but does not belong to this path, we have $z\notin V_j$.
{By} Claim~\ref{cl:1}, the vertex $z\in U\setminus\{h\}$ belongs to a path of even order carrying a
visited label in some other part of $P_h$.

Perform a switch in $P_h$ by replacing $V_j$ with $V_j'=(V_j\cup\{h\})\setminus\{t_{i+1}\}$ and taking $t_{i+1}$ as
the new omitted vertex. Denote the resulting optimal partition by $P'$. This partition need
not be one of the retained partitions. The path formerly carrying the label $S$ is replaced by
the path obtained from $R$ by adding the vertex $h$ and the edge $ht_{i-1}$.

Since $hz\notin E(F)$, the vertex $z$ has exactly one neighbor on this new path. All other
components of the $j$th part remain unchanged under this switch. By the preceding observation,
$z$ has at most one neighbor in each of these components. Consequently, the graph
$F[V_j'\cup\{z\}]$ is bipartite, since the bipartitions of the components of $F[V_j']$ can be chosen
independently so that all neighbors of $z$ in $V_j'$ receive the same color.

Let $P''$ be the partition obtained from $P'$ by transferring $z$ from its current part to $V_j'$.
Removing $z$ from its original path of even order leaves at most two components of odd total
order, exactly one of which has odd order. {Every} component of $F[V_j']$ adjacent to $z$
has even order. {So} inserting $z$ into $V_j'$ merges these components into a single component
of odd order. It follows that $o(P'')=o(P')+2=o(P_h)+2$, contradicting the optimality of
$P_h$. Therefore, $D_i\cup D_{i+1}$ induces a clique in $F$ for every $i$.
\end{proof}

We now count the visits, first by vertex and then by label. For $x\in U$, let $s(x)$ be the
number of labels visited by $x$. Each tight part of $P_x$ accounts for exactly one visit. Since
each of the remaining $q-s(x)$ parts contains at least three neighbors of $x$, we have
\[
 d_H(x)\ge d_F(x)\ge 2s(x)+3(q-s(x))=3q-s(x).
\]
In particular, $x$ makes at least $3q-d_H(x)$ visits. To give every vertex the same lower bound
on its total contribution, we assign each visit made by $x$ the weight $w_q(x)=11/(3q-d_H(x))$.
{Then} $s(x)w_q(x)\ge 11$. Also, $w_q(x)\le 11/6<2$ by the maximum degree assumption. For
$X\subseteq U$, put $w_q(X)=\sum_{x\in X}w_q(x)$. Since $U\subseteq T_q(H)$, the hypothesis of the theorem gives
$w_q(Q)\le 20$ for every clique $Q$ of $F[U]$.

For each $S\in\mathcal S$, let $W_S$ be the total weight of all visits to $S$. Summing first over the vertices
gives $\sum_{S\in\mathcal S} W_S=\sum_{x\in U}s(x)w_q(x)\ge 11|U|$. To bound the same sum from above, let $b_S$ denote
the number of grandchildren of $S$ in $T$. We shall prove that $W_S\le 11(m_S-1)+2(b_S-1)$.

Fix $S\in\mathcal S$ and write $m=m_S$. The sets $D_0,\ldots,D_{m-1}$ partition the visitors of $S$. By
Claim~\ref{cl:2}, we have $w_q(D_i\cup D_{i+1})\le 20$ for every $i$. If $m=3$, any two classes are consecutive
in the cyclic order, so all the visitors form a clique. {Then} $W_S\le 20=11(m-1)-2$, which
suffices since $b_S\ge 0$.

Suppose now that $m\ge 5$ and some child $t_i$ of $S$ is a leaf of $T$. Only partitions in the
subtree rooted at $t_i$ can satisfy $R_S(P_x)=C_S-t_i$, so $D_i=\{t_i\}$. Since $m$ is odd, deleting $D_i$
leaves $m-1$ classes that can be paired consecutively along the remaining path. Each pair
has total weight at most 20. {Therefore,}
\[
 \begin{aligned}
 W_S&\le w_q(t_i)+20\frac{m-1}{2}\le 2+10(m-1)\\
    &\le 11(m-1)-2\le 11(m-1)+2(b_S-1),
 \end{aligned}
\]
where the third inequality uses $m\ge 5$.

Finally, suppose $m\ge 5$ and none of the children of $S$ is a leaf. Each of its $m-1$ children
has at least one child, so $b_S\ge m-1$. Each visitor is counted twice when we sum over the
$m$ pairs of consecutive classes. {This gives} $2W_S=\sum_{i=0}^{m-1}w_q(D_i\cup D_{i+1})\le 20m$. Since $m\ge 5$, it
follows that $W_S\le 10m\le 11(m-1)+2(m-2)\le 11(m-1)+2(b_S-1)$. This proves the
desired bound for every label.

Let $s_0$ be the number of children of the root $h_0$. Each label other than these $s_0$ labels
is a grandchild of exactly one label in $\mathcal S$. Consequently, $\sum_{S\in\mathcal S}(b_S-1)=-s_0$. Using
$|U|=1+\sum_{S\in\mathcal S}(m_S-1)$, we conclude that
\[
 11|U|\le\sum_{S\in\mathcal S} W_S\le 11\sum_{S\in\mathcal S}(m_S-1)+2\sum_{S\in\mathcal S}(b_S-1)=11(|U|-1)-2s_0<11|U|,
\]
a contradiction. {Therefore,} $\chi(H)\le 2q$.
\end{proof}

For $q=10$, the reciprocal weights in Theorem~\ref{thm:1} admit a linear upper bound on the
relevant range of degrees.

\begin{proof}[Proof of Corollary~\ref{cor:1}]
For $20\le d\le 24$, we have $(30-d)(d-14)=60+(d-20)(24-d)\ge 60$.
It follows that $1/(30-d)\le(d-14)/60$. {So} every clique $Q$ of $H[T_{10}(H)]$ satisfies
\[
 \sum_{v\in Q}\frac{1}{30-d_H(v)}\le\frac{1}{60}\sum_{v\in Q}(d_H(v)-14)\le\frac{109}{60}<\frac{20}{11}.
\]
As $\Delta(H)\le 24=3\cdot 10-6$, Theorem~\ref{thm:1} gives $\chi(H)\le 20$.
\end{proof}

\section{Proofs of Theorems \ref{thm:2} and \ref{thm:3}}\label{sec:3}
We first prove the sharp clique bound in Theorem~\ref{thm:2}. Until the end of its proof, let $G$ be
a $4$-regular simple graph, let $H=L(G)^2$, and let $Q$ be a nonempty clique of $H$. We call
the edges of $G$ belonging to $Q$ \emph{selected edges}. Write $k=|Q|$, $p(x)=|\{e\in Q:x\in e\}|$ and
$r=\max_{x\in V(G)}p(x)$. {Here} $p(x)$ counts the selected edges incident with $x$. All degrees and
neighborhoods without subscripts refer to $G$.

Every edge of $G$ conflicts with at most $24$ other edges. For $e\in E(G)$, we call the difference
$\ell(e)=24-d_H(e)$ the \emph{loss} of $e$, and we put $L=\sum_{e\in Q}\ell(e)$. The linear weight of $Q$ in
Corollary~\ref{cor:1} is $\wt_H(Q)=\sum_{e\in Q}(d_H(e)-14)=\sum_{e\in Q}(10-\ell(e))=10k-L$. Since $d_H(e)\ge20$
is equivalent to $\ell(e)\le4$, Theorem~\ref{thm:2} requires us to prove $L\ge10k-108$ whenever every
selected edge has loss at most four, and to give an example attaining equality. We assume
this restriction on the individual losses throughout the proof unless otherwise stated.

We begin with a formula for the loss of a single edge. Lemmas~\ref{lem:2}--\ref{lem:4} then settle the
cases $k\le12$ or $r\le2$. For $k\ge13$, Lemmas~\ref{lem:5}--\ref{lem:8} treat the case $r=4$, and Lemmas~\ref{lem:9}--\ref{lem:16}
treat the case $r=3$.

For an edge $xy\in E(G)$, let $Z(xy)=(N(x)\cup N(y))\setminus\{x,y\}$. The loss of $xy$ depends only
on the common neighbors of its endpoints and the edges induced by $Z(xy)$.

\begin{lemma}\label{lem:1}
For every edge $xy\in E(G)$, we have $\ell(xy)=4|N(x)\cap N(y)|+|E(G[Z(xy)])|$.
\end{lemma}
\begin{proof}
There are six edges incident with $x$ or $y$ other than $xy$. If $x,y$ have $t$ common
neighbors, then $6-2t$ members of $Z(xy)$ are adjacent to just one endpoint and each supplies
three more edges. The remaining $t$ members supply two each. Edges within $Z(xy)$ occur
twice. Subtracting one copy of each gives the formula.
\end{proof}

In particular, counting only in a known subgraph gives a lower bound on loss. For a
selected edge in a triangle there is just one common neighbor and $Z$ is independent. For an
edge in no triangle, each $4$-cycle through it contributes a distinct opposite edge in $Z$. We
will use both facts repeatedly.

\begin{lemma}\label{lem:2}
If $k\le11$ or $r\le2$, then $L\ge10k-108$. In fact, $r\le2$ implies $k\le12$. These
assertions hold without the restriction $\ell(e)\le4$.
\end{lemma}
\begin{proof}
Call an edge of loss zero a \emph{full edge}. Neither endpoint lies in a triangle and the edge
belongs to no $4$-cycle. We first show that at most seven pairwise conflicting edges can be
full. Consider such a family and let $v$ be incident with the largest number $s$ of its edges. If
$s=1$ the family is a matching, and each of its edges other than a fixed edge must meet one
of six other neighbors of the endpoints of the fixed edge.

Suppose $s\ge2$. Then $N(v)$ is independent. Call family edges from $N(v)$ to the outside
of $N[v]$ \emph{spokes}. Two spokes with different inner endpoints have distinct adjacent outer
endpoints. Equality of the outer endpoints gives a $4$-cycle, {as would an edge from either
inner endpoint to the other outer endpoint,} and otherwise the adjacency
is forced by conflict. Three spokes cannot have three distinct inner endpoints, since their
outer endpoints would form a triangle. If they have just two inner endpoints, the two outer
endpoints at the repeated inner endpoint form a $4$-cycle with that inner endpoint and the
third outer endpoint. {It follows that} any three or more spokes have a common inner endpoint.

If $s\ge3$, {a family edge} outside $N[v]$ would have to {conflict with} all $s$ edges at $v$. One of
its endpoints would be adjacent to two of their other endpoints, giving a forbidden $4$-cycle.
There are at most four edges at $v$ and three spokes. If $s=2$, write $va,vb$ for the two edges.
There are at most two spokes. Each family edge outside $N[v]$ has one end adjacent to $a$
and the other to $b$, since no vertex other than $v$ can be adjacent to both. Each of the three
available neighbors of $a$ is used at most once in this way, as two such edges through it would
form a $4$-cycle with $b$. The bound is again seven. {For} $k=11$ we have $L\ge4$, and
$k\le10$ is immediate.

Suppose next that $r\le2$ and $k\ge12$. Let $S$ be the endpoint set of $Q$. For $e=uv\in Q$,
let $A_e$ be the multiset union of $N(u)\setminus\{v\}$ and $N(v)\setminus\{u\}$. Every other selected edge
has an endpoint among these six positions. Set $\rho_e=\sum_{x\in A_e}p(x)-(k-1)\ge0$. Then
$\sum_{x\in A_e}(2-p(x))+\rho_e=13-k$. {It follows that} $k\le13$, every position belongs to $S$, and $G$
has no edge from $S$ to its complement. A repeated vertex $x$ would contribute at least
$2(2-p(x))+p(x)\ge2$ to the left side, since its $p(x)$ edges are counted twice. {All} six
positions are distinct.

If $k=13$, all positions have $p=2$ and all $\rho_e$ vanish. Every $x\in S$ occurs in some $A_e$,
since it has a neighbor in $S$ joined to it by an unselected edge and that neighbor is on a
selected edge. If $k=12$, let $b$ count the vertices with $p=1$. Each such vertex $x$ occurs in
the sets $A_e$ exactly $\sum_{y\in N(x)}p(y)-p(x)=7-|\{y\in N(x):p(y)=1\}|$ times. The total for
these vertices is at most twelve. Since $b$ is even and each contributes at least three, $b\le4$.
If $b=4$ each contributes at least four, which is impossible. If $b=2$ each contributes at
least six, forcing every $\rho_e=0$. If $b=0$, then $G[S]$ has twelve vertices and twenty-four edges.
Each selected edge has conflict degree at most twenty-three, as required.

In the remaining cases $\rho_e=0$ for every $e$. The indicator of $A_e$ is zero at both ends of
$e$ and takes opposite values at the ends of every other selected edge. The graph $(S,Q)$
consists of paths and cycles. Any cycle must be odd, by alternating values along the path
left by removing one of its edges. An edge outside that cycle would provide an indicator
two-coloring the cycle. {So} $(S,Q)$ is a $13$-cycle or a path on thirteen vertices. At a vertex
$v$ of selected degree two, take its two edges $e=uv$ and $f=vw$. The indicators of $A_e,A_f$
differ at $u,w$ and, by alternating along the remaining edges, everywhere except $v$. Yet the
other two neighbors of $v$ lie in both sets, a contradiction.
\end{proof}

For twelve selected edges it suffices to consider the neighborhood of an edge of loss zero.
We first estimate the losses on one side of such an edge.

\begin{lemma}\label{lem:3}
Let $x_1,x_2,x_3$ be pairwise nonadjacent neighbors of $u$. Suppose $n$ selected edges
go from these three vertices to the outside of $\{u,x_1,x_2,x_3\}$. Their total loss is at least $A(n)$,
where
\[
 \begin{array}{c|rrrrrrrrrr}
 n &0&1&2&3&4&5&6&7&8&9\\ \hline
 A(n)&0&0&0&0&2&4&8&10&12&14
 \end{array}
\]
\end{lemma}
\begin{proof}
Call these edges spokes and assume $n\ge4$. Classify their outer endpoints by all their
neighbors among the three $x_i$, including those reached by unselected edges. Let $P_i$ consist
of the endpoints adjacent just to $x_i$, and $D_i$ of those adjacent to both other vertices but not
$x_i$. Write $u_i=|P_i|$, $d_i=|D_i|$, $U=\sum_i u_i$, $D=\sum_i d_i$, and let $t$ count the endpoints adjacent
to all three. Capacity at the inner vertices gives $u_i+D-d_i+t\le3$ and $U+2D+3t\le9$.
Every vertex of $P_i$ is adjacent to all vertices of $P_j$ for $j\ne i$ and of $D_i$, by conflict. If $u_i=3$,
the capacity bound excludes $t>0$ and all $D_j$ for $j\ne i$. The required adjacencies exclude
$D_i$ as well.

The total loss of the spokes ending in the $P_i$ is at least
\[
 B=\sum_i u_i(u_i-1)(U-u_i+d_i)+3u_1u_2u_3+\sum_i u_i(U-u_i)d_i.
\]
Indeed, for $z\in P_i$ and $\{i,j,h\}=\{1,2,3\}$, the edges within $Z(x_i z)$ include all edges from
$P_i\setminus\{z\}$ to $P_j\cup P_h\cup D_i$, those between $P_j$ and $P_h$, and those from $P_j$ to $D_j$ and from $P_h$ to
$D_h$. These families are disjoint.

A spoke ending at a vertex adjacent to all three $x_i$ loses at least two, from the edges
joining $u$ to the other two vertices. For $z\in D_i$, a spoke $x_jz$ loses at least $d_i+t$, from $ux_h$
and the edges of $x_h$ to $D_i\setminus\{z\}$ and to the $t$ common neighbors. Say that $z\in D_i$ is \emph{used
twice} if both of its spokes are selected. This can occur in at most one class $D_i$. Indeed, if $z$
is used twice and $w\in D_j$, then $x_iw$ cannot be selected. Its conflict with $x_jz$ would force
$zw$. The edge $x_hz$ would then have a common neighbor $w$ and the additional internal edge
$ux_j$, giving loss at least five.

If $t=0$, let $\delta$ count the spokes ending in classes $D_i$ with $d_i=1$. Otherwise set $\delta=0$. We
have $\delta\le4$. Put $\eta=2$ if $t=0$, all three classes $D_i$ are nonempty and some vertex is used
twice, and put $\eta=0$ otherwise. To justify the extra two units, suppose $z\in D_i$ is used twice.
Vertices $w\in D_j$ and $w'\in D_h$ must select $x_hw$ and $x_jw'$, respectively. Their conflict forces
$ww'$. We can count $x_iw'$ for $x_hw$ and $x_iw$ for $x_jw'$ in addition to the previous contributions.
{The} required total is at least $B+2(n-U)-\delta+\eta$.

We give the arithmetic details. It suffices to have $B\ge2U-4+\delta-\eta$ for $n\ge6$, and the
right side may be reduced by two for $n=4,5$. When $t=0$ we have $n=U+D+f$, where
$f$ is the number of vertices used twice and $f\le\max_i d_i$.

For $U=0$ the bound follows from $\delta\le4$. For $U=1$ we need only check $n\ge6$ and
$\delta\ge3$. All three $D_i$ must be nonempty, since two singleton classes with one vertex used
twice supply at most three spokes. Since $D\le4$, some vertex is used twice, so $\eta=2$.

For $U=2$ we may suppose $t=0$, so $D\le3$. If just one $D_i$ is nonempty, either $\delta=0$
or $n\le4$ and $\delta\le2$. If two are nonempty and $D=2$, then $n\le5$, $\delta\le3$ and $B\ge1$. For
the distribution $(1,1,0)$ some positive $u_i$ has $d_i>0$, and for $(2,0,0)$ capacity forces $d_i\ge1$
at the repeated index. If two are nonempty and $D=3$, then $\delta\le2$. For $(1,1,0)$ the $d_i$ at
the two positive indices sum to three, giving $B\ge3$. For $(2,0,0)$ the repeated index has
$d_i\ge2$, giving $B\ge4$. If all three classes are nonempty, they are singletons, the distribution
is $(1,1,0)$ and $B\ge2$. For $n\ge6$ we also have $\eta=2$.

For $U=3$, the distribution $(1,1,1)$ gives $B\ge3+2D$, with $\delta=0$ for $D=0$ and $\delta\le2$
for $D=1$. For $(2,1,0)$, taking $u_i=2$ gives $B\ge2+4d_i$. If $d_i=0$ then $D+t\le1$, so either
$t>0$ and $\delta=0$ or $n\le5$ and $\delta\le2$. The distribution $(3,0,0)$ would give $n=3$.

Finally suppose $U\ge4$. If some $u_i=3$, then $n=U$, $\delta=0$ and $B\ge6(U-3)\ge2U-4$.
Otherwise four vertices start with distribution $(2,2,0)$ or $(2,1,1)$, giving at least eight or
ten from the first two terms of $B$. Each further vertex increases these terms by at least two.
{This gives} $B\ge2U$, which suffices.
\end{proof}

\begin{lemma}\label{lem:4}
If $k=12$, then $L\ge12$.
\end{lemma}
\begin{proof}
We may choose $uv\in Q$ with $\ell(uv)=0$. Otherwise the assertion is immediate. The
sets $X=N(u)\setminus\{v\}{=\{x_1,x_2,x_3\}}$ and $Y=N(v)\setminus\{u\}$ are disjoint triples with independent union. Call
the selected edges from $u$ to $X$ and from $v$ to $Y$ \emph{root edges} and denote their numbers by
$a,b$, respectively. The remaining selected edges, apart from $uv$, are spokes from $X$ or $Y$ to
vertices outside these eight vertices. Let their numbers be $x,y$, so $x+y=11-a-b$.

Let $B_b(x)$ bound from below the loss of the $x$ spokes from $X$ together with the $b$ root
edges on the opposite side. The corresponding bound $B_a(y)$ counts {a disjoint set of edges}. Write $T$
for the outer endpoints of the $x$ spokes. Each must be adjacent to the $b$ specified vertices in
$Y$, so $|T|\le3$ when $b>0$. The minimum number of ordered pairs of distinct objects in the
same box when $x$ objects occupy three boxes is attained by balancing their sizes. Its values
are
\[
 \begin{array}{c|rrrrrrrrrr}
 x&0&1&2&3&4&5&6&7&8&9\\ \hline
 F(x)&0&0&0&0&2&4&6&10&14&18.
 \end{array}
\]
We may take $B_0(x)=A(x)$ by Lemma~\ref{lem:3}. For $b=1$ take $B_1(x)=\max\{A(x),2F(x)\}$,
increasing $B_1(3)$ to two. Indeed, another spoke $x_i z'$ at the same inner vertex as $x_i z$
contributes the edge from $z'$ to the specified vertex of $Y$. Another spoke $x_jz$ at the same
outer endpoint contributes $ux_j$. Each count gives at least $F(x)$. For $x=3$, a repeated
endpoint already gives two units. Otherwise, if two outer endpoints each have at least
two neighbors in $X$, the edges from $u$ to the additional neighbors give two units. In the
remaining case two outer endpoints have just their own inner neighbors in $X$. They must be
adjacent, and their common neighbor in $Y$ gives an internal edge for each of their spokes.

For $b=2$ we have $x\le6$ and take $B_2(x)=2x+2F(x)$. Each opposite root edge loses at
least $|T|$ from the edges joining the other specified vertex to $T$. The $x-|T|$ outer endpoints
used twice supply two units each and each ordered pair at a common inner endpoint supplies
two more. For $b=3$, $x\le3$ and $|T|=x$. Each opposite root edge loses at least $2x$, giving
$B_3(x)=6x$.

By symmetry let $a\ge b$. Substituting $y=11-a-b-x$ and minimizing $B_b(x)+B_a(y)$
over the permitted integers $x$ gives
\[
 \setlength{\arraycolsep}{3.5pt}
 \begin{array}{c|rrrrrrrrrr}
 (a,b)&(0,0)&(1,0)&(1,1)&(2,0)&(2,1)&(2,2)&(3,0)&(3,1)&(3,2)&(3,3)\\ \hline
 \text{minimum}&12&12&12&14&14&18&12&18&24&30.
 \end{array}
\]
Every entry is at least twelve.
\end{proof}

By Lemmas~\ref{lem:2} and~\ref{lem:4}, it remains to consider $k\ge13$ and
$r\in\{3,4\}$. We assume $k\ge13$ throughout the analysis of these two cases.
We first study a vertex $v$ incident with four selected edges. We call $v$ a
\emph{center} and the four edges its \emph{root edges}. Put $A=N(v)$, let $B$
consist of the vertices outside $N[v]$ with a neighbor in $A$, and write
$M(z)=N(z)\cap A$ and $m(z)=|M(z)|$ for $z\in B$. Here we call the vertices of
$A$ \emph{labels}. A selected edge from $A$ to $B$ is a \emph{spoke}, and a
selected edge outside $N[v]$ is a \emph{remote edge}. We extend $M(z)=N(z)\cap A$
to all vertices outside $N[v]$. For a remote edge $xy$, conflict with the four
root edges requires $M(x)\cup M(y)=A$. Both ends must be in $B$, since otherwise
one would have five neighbors. Write $b,f$ for the numbers of spokes and remote
edges.

\begin{lemma}\label{lem:5}
For a center $v$, $A$ is independent, $k=4+b+f$ and $f\le4$. If $f=4$, then
$L\ge10k-108$.
\end{lemma}

\begin{proof}
Suppose $A=\{a_1,a_2,c,d\}$ contains $a_1a_2$. Both $va_1,va_2$ have a common
neighbor term of four in Lemma~\ref{lem:1}. {So} there is no other edge
within $A$, and any vertex of $B$ adjacent to $a_1$ or $a_2$ has just that label.
There are no remote edges, since covering $a_1,a_2$ leaves no endpoint to cover
$c,d$.

Let $u,w$ count the spokes from $\{a_1,a_2\}$ and $\{c,d\}$, respectively, with
outer endpoint sets $U,T$. Then $|U|=u$, {$u+w\ge k-5\ge8$}, $u\le4$ and
$w\le6$. {Indeed, at most one selected edge lies within $A$.} Both sets are
nonempty, and conflict forces all edges between them{, so} $|T|,u\le3$.
If $u=3$, each vertex of $T$ has just one label, giving $w\le3$.
{This leaves $u=2$, $w=6$ and $|T|=3$, with all three members of $T$
adjacent to both $c$ and $d$. For any $z\in T$,} the four edges between
$T\setminus\{z\}$ and $U$, together with $vd$, are internal to $Z(cz)${,
contrary to $\ell(cz)\le4$}. {Therefore} $A$ is independent, and the
count of $k$ follows.

Each $z\in B$ contributes at least $m(z)(m(z)-1)$ to the sum of losses of the
root edges, since $zy$ is internal to $Z(vx)$ for distinct $x,y\in M(z)$. If $a$
and $d'$ are the numbers of vertices with three and two labels, then
$6a+2d'\le16$. A vertex with four labels cannot be on a remote edge. Each remote
edge is incident with a vertex with three labels or joins two vertices with two
labels.

Assume $f\ge4$. If $a=2$ then $d'\le2$, giving at most three remote edges.
If $a=1$ and the vertex $z$ with three labels is on a remote edge $zt$, all
remaining remote edges join vertices with two labels. Each must meet $t$ or
a neighbor of $t$ in $B$, as $z$ has no other neighbor there. If $m(t)=1$,
at most two neighbors other than $z$ are available, each with room for only
one further remote edge. If $m(t)=2$, there is at most one such neighbor and
it can be on at most two remote edges including the one to $t$. Again $f\le3$.

Consequently all remote endpoints have two labels. They induce a graph of
maximum degree two, in which the remote edges still pairwise conflict. All
lie on a single path or cycle. A path accommodates at most three. On a cycle
of length at least six the possible positions relative to a fixed edge are
$-2,-1,1,2$, and among any three of these there is a pair at distance three.
Only a $4$- or $5$-cycle remains. Along each remote edge the two label sets
are complementary. On a fully selected $4$-cycle the other two vertices
contribute their four edges to $A$ and their mutual edge to the loss of any
cycle edge. A $5$-cycle cannot alternate complementary sets throughout.
{So} $f=4$, on four consecutive edges of a $5$-cycle.

Write the cycle as $z_0z_1z_2z_3z_4z_0$, with $z_4z_0$ unselected. The label
sets are $X,Y,X,Y,X$, where $X,Y$ partition $A$ into pairs. Each selected
cycle edge loses at least four from the edges to $A$ of its two other cycle
neighbors. The root edges lose at least $5\cdot2+2=12$ in total, with $z_4z_0$
counted for the two labels of $X$. {This gives} $L\ge28$.

For $X=\{x,x'\}$, the neighbors of $x$ are $v,z_0,z_2,z_4$. Each of $xz_0,xz_4$
has a common neighbor and the internal edge $vx'$. The loss of $xz_2$ includes
$vx',z_0x',z_4x',z_0z_1,z_4z_3$. {Therefore} all spokes start in $Y$,
so $k\le14$. The bound $L\ge28$ suffices for $k\le13$. If $k=14$, all six
spokes from $Y$ are selected. For $Y=\{y,y'\}$, $yz_1$ loses at least three
from $vy',z_3y',z_2z_3$, and the same holds at $z_3$ and for the other label.
{This gives} $L\ge28+12=40$.
\end{proof}

We may {now} take $f\le3$ at every center. We call a vertex of $B$
\emph{active} if it is the endpoint of a spoke. The following observations
will be used for all centers. For distinct $x,y\in A$ let $c_{xy}$ count the
vertices of $B$ adjacent to both. For a root edge $vx$ and a spoke $xz$ we have
\[
 \ell(vx)\ge\sum_{y\in A\setminus\{x\}}c_{xy},\qquad
 \ell(xz)\ge\sum_{y\in M(z)\setminus\{x\}}c_{xy}.
\]
For the second inequality, each $y$ contributes $vy$ and its edges to the other
common neighbors of $x,y$ in $B$. We call these contributions the \emph{basic
count} for a spoke. It uses no edges internal to $B$.

Spokes $xz,yw$ with $x\notin M(w)$ and $y\notin M(z)$ force $zw$. If $zw$
exists and $x\in M(z)\cap M(w)$ with $m(z)\ge2$, then $xz$ cannot be selected,
since a common neighbor and a positive basic count give loss at least five.
An active vertex with the single label $x$ must be adjacent to every active
vertex lacking $x$. There are at most three such vertices, and at most three
vertices with label $x${, so} at most six vertices are active. This also
holds if they all have at least two labels, since there are just twelve edges
from $A$ to $B$.

Finally, for a remote edge $xy$ the set $Z(xy)$ contains $A$. Every other
neighbor $z\in B$ of either endpoint contributes its $m(z)$ edges to $A$. If
the endpoints share a label, {the loss of $xy$} is already four, so the
edge cannot conflict with another remote edge.

\begin{lemma}\label{lem:6}
If a center has four common neighbors with some other vertex, or three common
neighbors with each of two other vertices, then $L\ge10k-108$.
\end{lemma}
\begin{proof}
Let $U$ count active vertices with one label, and let $t,h$ count the spokes
ending at vertices with at least three labels and with exactly two labels,
respectively. Write $d$ for the number of all vertices with two labels.
{Then} $b=t+h+U$.

Suppose first that $M(z)=A$. Each root edge loses at least three. The remaining
vertices have at most two labels, and the label pairs are disjoint, so $d\le2$.
A remote edge is possible only for $d=2$, and then $f\le1$. Each label occurs
at most twice among the active vertices with one label. We have $U\le4$, since
otherwise each represented label must occur at least $U-3$ times to allow
all required adjacencies between different labels. For $U=5$ this would require
a partition of five into twos, and for $U\ge6$ it is impossible.

If $d=0$ then $k\le12$. If $d=1$ then $b\ge9$, $t\ge3$, $h\le2$ and $k\le14$.
The basic counts give $L\ge14+3t+\max\{0,t-2\}+2h$. This suffices for $k=13$.
For $k=14$ we must have $t=4$, $h=2$, giving $32$.

For $d=2$ the two pairs are complementary and each label can occur singly at most
once. If a vertex with two labels is active, then $U\le3$, since for $U=4$ each
of the four single-label vertices already has three required neighbors in $B$.
If both vertices with two labels are active, they must be adjacent, leaving
each just one position for single-label neighbors of the opposite pair.
{So} $U\le2$ in that case. We have $L\ge16+4t+2h$. With at most one active
pair, $b\le9$. For $k=13$ we have $t+h\ge4$, and for $k=14$ we need an active
pair and have $t+h\ge6$, with $h\le2$. With both pairs active, $b\le10$, and
for $k=13,14$ we have $t+h\ge6,7$, respectively, with $h\le4$. These bounds
suffice{, giving $L\ge36$ for $k=14$ in either case}. For $k=15$ we must
have $t=h=4$, $U=2$ and $f=1$. The two endpoints of the remote edge together
see both single-label vertices, giving two more units and $L\ge42$.

We may now assume there are two vertices with three labels. There are exactly
two, since they already contribute twelve to the root losses. Root edges at
their common labels have loss four{, so} any label pair must avoid the
common labels, and $d\le2$. Every remote edge meets one of the two vertices
with three labels, so $f\le2$.

If the triples agree, $d=0$ and each label in the triple occurs singly at most
once. For $t=0$ we have $b\le6$, so $k\le12$. For $t>0$ an active vertex
carrying just the missing label must be adjacent to an active vertex carrying
the triple, so there is at most one such vertex. If present, it must also meet
all other active single-label vertices, {so} $U\le3$. The same bound holds
in its absence. Each spoke to a triple loses at least four. {This gives}
$L\ge12+4t$ and $k\le9+t$, enough for $k=13,14$.

For $k=15$ we have $t=6$, $U=3$ and $f=2$. All three single labels belong to
the triple, since a vertex with the missing label would need four neighbors in
$B$. The three vertices form a triangle, adding one to the loss of each of
their spokes. If the two remote edges share their other endpoint, each loses
at least three from the other triple. Otherwise their other endpoints must be
adjacent and carry the missing label. Each remote edge loses at least one and
the root edge at the missing label gains their joining edge. {This gives}
$L\ge36+3+3=42$.

It remains to consider distinct triples. Write $A=\{a,b_0,i,j\}$ and
$M(z_i)=A\setminus\{i\}$, $M(z_j)=A\setminus\{j\}$. The only possible pair is
$\{i,j\}$. The spokes $jz_i,iz_j$ cannot both be present, since they would force
$z_i z_j$, increasing the loss at $va$ beyond four{, so} $t\le5$. A spoke
to a triple loses at least three at a common label and at least two otherwise,
with at most one spoke of the latter kind. Consequently $L\ge12+2d+3t-1+h$.
When $f=2$, the remote edges must be $z_iw_i,z_jw_j$ with $M(w_i)=\{i\}$,
$M(w_j)=\{j\}$ and $w_iw_j\in E(G)$. Indeed, any other permitted endpoint would
share a label with its partner. The vertices $w_i,w_j$ need not be active.

If a vertex $y$ carrying $\{i,j\}$ selects $iy$ and $z_i$ has a spoke from $a$
or $b_0$, then $z_i y$ is forced. Neither vertex can then select its edge from
$j$, and the sole neighbor of $z_i$ in $B$ is $y$. Interchanging $i,j$ gives
the symmetric rule. {So} if both spokes at $y$ are selected, neither triple
can have a spoke from a common label and $t\le1$. If $t\ge4$, both triples
have a spoke from a common label. Each active pair then selects just one spoke
and must be adjacent to the triple missing its selected label. Distinct active
pairs require distinct triples.

When $d=2$, neither $i$ nor $j$ occurs singly{, so} $U\le2$, $f\le1$ and
$b\ge8$. If some pair selects twice then $b\le1+4+2=7$. Otherwise $h\le2$,
so $t\ge4$ and $h\ge1$. An active pair must meet its required triple and all
active single-label vertices, giving $U\le1$. If $h=1$ then $b\le5+1+1=7$.
If $h=2$ neither triple can select a noncommon label, so $b\le4+2+1=7$.

When $d=1$, each label occurs singly at most once. Four active single-label
vertices leave no room to meet an active vertex lacking one of their labels,
so $U\le3$ as $b\ge7$. Double use of the pair would give $t\le1$,
{so $b\le1+2+3=6$, a contradiction. Therefore} $h\le1$ and $t\ge3$.
If $t=5$ and $h=1$, the pair must meet one triple, say $z_i$. No active
single label $i$ is possible, and at most one of $a,b_0$ can occur singly at
an active vertex, since the pair has only one position left{, so} $U\le2$
in this case, giving $b\le8$ in all cases. For $k=13$ the {preceding} bound
on $L$ suffices.

When $d=0$, the common labels occur singly at most once each and $i,j$ at most
twice each. As above $U\le4$. If both triples are active then $i,j$ occur singly
at most once each among active vertices and $U\le3${, so} $b\le8$. For
$k=13$ we have $t\ge3$ and the {preceding} bound suffices if $t\ge4$.
If $t=3$ then $U=4$. The label missing from an active triple can occur singly
at most once among active vertices. {At} least three distinct single labels
occur. Each of the four vertices is on a triangle with two of the others, so
its spoke loses at least one more unit.

Finally, if $d\le1$ and $k=14$, we need $b=8$, $f=2$. This forces $t=5$, $U=3$,
$h=0$. Indeed, for $d=0$ one active triple gives $b\le7$, and for $d=1$ an
active pair would force $t\ge4$ and a connection to a triple already saturated
by a remote edge. The three single labels are distinct and include at least
one of $i,j$, say $i$. Its vertex must be $w_i$, as it has to meet $z_i$.
Since $w_i$ already meets $i,z_i$ and the other two active single-label vertices,
$w_j$ must be one of the latter{, so} each remote edge loses at least two
from the other two singles, and the three spokes at the singles each lose at
least one from their triangle. This gives $L\ge12+14+4+3{=33}\ge32$.
\end{proof}

We turn to a center for which every vertex of $B$ has at most two labels. Call
a vertex with two labels \emph{double} and one with a single label \emph{single}.
A double vertex at which both spokes are selected will be called \emph{twice
used}. Two twice used vertices have equal or complementary label pairs. Indeed,
if their pairs overlap in one label, selecting the two noncommon labels forces
adjacency, precluding the spokes at the common label. The same argument shows
that a double vertex sharing just one label with a twice used vertex can select
only the shared label.

\begin{lemma}\label{lem:7}
If every member of $B$ has at most two labels, then $L\ge10k-108$.
\end{lemma}

\begin{proof}
Let $d$ count the double vertices, and $U$ the active singles. There are
$12-2d$ singles altogether. Root losses total at least $2d$, and a spoke at a
double vertex with pair $\{i,j\}$ loses at least $c_{ij}$.

Remote edges join complementary pairs. Their endpoints induce a graph of
maximum degree two, so the remote edges lie on one path or cycle. Their total
loss is at least four for $f=2$ and eight for $f=3$. Indeed, for $f\ge2$ every
remote edge sees at least one further double vertex at its ends, supplying two
units. No common such neighbor is possible, as it would supply a common
neighbor term as well. For $f=3$ at least one edge has a further neighbor at
each end, since a path has only two end edges. Then $d\ge4$, as complementary
pairs cannot alternate on a triangle. If $d=4$, the three edges are consecutive
and their four endpoints have two complementary pairs twice each.

If $b\le6$, then $b=6$, $f=3$ and $k=13$. For $d\ge5$ at most two spokes end
at singles, giving $L\ge10+8+4=22$. For $d=4$ each label occurs singly once.
All four singles cannot be active, since they would form a clique and have
no room to meet a required active double vertex{, so} $U\le3$ and
$L\ge8+8+2\cdot3=22$.

Now $b\ge7$, so some vertex is twice used. If complementary pairs $P,P'$ are
both twice used, every active vertex carries a subset of one of these pairs.
A mixed pair could select only its common label with each twice used vertex,
which is impossible. All active vertices on opposite sides are adjacent, so
each side has at most two, and {therefore} exactly two, active vertices.
{It follows that} $b=7$ or $8$. For $b=7$ at least three vertices are
twice used, two on one side. Root losses are at least six and the basic count
at double vertices is at least $4\cdot2+2=10$. At least three labels each
send out two spokes. For each such spoke the {endpoint in $B$ of the other
spoke with the same} label has two edges to the opposite side, both internal
to the relevant $Z$. These add twelve in total. Since $f\ge2$,
$L\ge6+10+12+4=32$ and $k\le14$. For $b=8$ the same counts give $8+16+16=40$
before remote losses. Only $f=3$ requires more, and it adds at least eight.

Suppose now all $h\ge1$ twice used vertices have pair $P=\{1,2\}$, with
complementary pair $P'$. A spoke from $P'$ must end at a vertex carrying a
subset of $P'$. Such spokes have distinct endpoints, each adjacent to every
twice used vertex. Their number $\beta$ therefore satisfies $1\le\beta\le2$,
since $P$ supplies at most six spokes{ and a twice used vertex has at most
two neighbors in $B$}. {So} $b\le8$.

If $h=3$, the basic count of a spoke at a twice used vertex is three. The
other two twice used vertices both meet a common active vertex on the opposite
side, giving two further units. This is impossible. If $h=2$, $b=8$, each
label of $P$ supplies one further spoke, with distinct endpoints $w_1,w_2$.
Each spoke at a twice used vertex already loses four, two in the basic count
and two from the other twice used vertex to the opposite endpoints.
{So} neither $w_i$ may meet either opposite endpoint. Conflict requires
both $w_i$ to carry all the selected labels on the opposite side. These labels
must therefore coincide. Their common label would be adjacent to $v,w_1,w_2$
and the two opposite endpoints, a contradiction. If $h=1$ there are at most
six active vertices, so $b\le7$.

It remains to treat $b=7$. We need $22$ for $f=2$ and $32$ for $f=3$. Suppose
$h=2$. If $\beta=2$, the fifth spoke from $P$ ends at a vertex $w$ that, by
the preceding argument, cannot meet {either of} the two opposite endpoints.
It carries their common selected label, so it is mixed. The four spokes at
twice used vertices each lose four, and $d\ge3$ gives $L\ge16+6$. If $f=3$,
then $d\ge5$ because the four-vertex arrangement described earlier has no room
for a mixed pair. {This gives} $L\ge16+10+8$.

If $h=2$ and $\beta=1$, write $w_1,w_2$ for the two other endpoints on the $P$
side. The sole opposite endpoint $y$ meets both twice used vertices. The $w_i$
cannot both be single, for then $y$ must also meet them both. Neither can
carry the full pair $P$, since it would occupy the last position of both labels
and force a third twice used vertex. There is therefore a mixed pair. Each
of the four spokes at twice used vertices loses at least three, two from the
basic count and one from the other twice used vertex to $y$. {This gives}
$L\ge12+6+4=22$. For $f=3$, again $d\ge5$. Two mixed pairs give two additional
units on their own spokes. If one $w_i$ is single, its edge to $y$ counts for
both spokes from $i$ to twice used vertices. Either way $L\ge12+10+8+2=32$.

Let $h=1$ and let $z$ be the twice used vertex. If $\beta=1$ with opposite
endpoint $y$, each label of $P$ has two more active endpoints. The four are
distinct and none carries $P$. All four edges between the two groups of two
are forced. Each of their spokes gains two units from the other member of its
group to the opposite group. Since $y$ meets $z$ and every single among the
four, at least two are mixed. For $f=2$ this gives $L\ge8+6+2+2+4=22$.
For $f=3$ we have $d\ge5$ since $P$ occurs only once. Exactly two mixed
vertices would force $y$ to be single as well, giving three singles.
{So} at least three are mixed. Four give $L\ge8+10+2+4+8=32$. With
three, the edge from the one single to $y$ supplies the missing unit on the
corresponding spoke at $z$.

Finally let $h=1$ and $\beta=2$. Relabel so that $1,2$ send out three and
two spokes. Apart from $z$ their endpoints are $u_1,u_2$ and $w$, respectively.
If another vertex $z'$ carries $P$, it is one of the $u_i$ since all three
positions at $1$ are used. Both $z,z'$ must meet both opposite endpoints.
The two spokes at $z$ already lose four each. As in the case $h=2$, $b=8$,
the remaining $u_i$ and $w$ cannot meet the opposite endpoints, forcing a
label of degree at least five.

{So} neither $u_i$ carries $2$, and $w$ does not carry $1$. The vertex
$w$ meets both $u_i$. If it were single it would also have to meet both
opposite endpoints. {Therefore} $w$ is mixed and saturated, and its
other label $c$ is the common selected label on the opposite side. Since $c$
already meets $v,w$ and both opposite endpoints, neither $u_i$ carries $c$.
Both $u_i$ must therefore meet both opposite endpoints. Now $Z(1u_1)$
contains the three edges from $u_2$ to $w$ and those two endpoints, as
well as the two edges from $z$ to them. This contradicts $\ell(1u_1)\le4$.
\end{proof}

One possibility for a center remains. In dealing with it we are free to change
centers, since the existence of even one center covered by the previous lemmas
settles the desired inequality for the whole of $Q$.

\begin{lemma}\label{lem:8}
If $r=4$, then $L\ge 10k-108$.
\end{lemma}
\begin{proof}
By the preceding lemmas we can assume $k\ge 13$ and, at every center, that the
neighborhood is independent, $f\le 3$, exactly one vertex outside the closed neighborhood
has three labels and none has four. Fix a center {$v$} and denote the vertex with three labels by
$T$. Write $A=\{1,2,3,o\}$, $X=M(T)=\{1,2,3\}$, and let $i,j,l$ be a permutation of $1,2,3$.
Double vertices have either type $D_i$ with labels $X\setminus\{i\}$ or type $M_i$ with labels $\{i,o\}$. We call
the latter mixed. Write $d,m$ for the numbers of vertices of the two kinds and put $D=d+m$.
There are $9-2D$ singles, so $D\le 4$. Each label of $X$ has just two positions besides $v,T$.

Let $t,g,s,U$ count spokes at $T$, at vertices of types $D_i$, at mixed vertices and at singles,
respectively. Write $h$ for the number of twice used double vertices and $N$ for the number of
active vertices. Then $N\le 6$ and $b=t+g+s+U=N+\max\{t-1,0\}+h$, with $b\ge 6$.
We need $L\ge 10(b+f)-68$. We collect estimates for the three families of selected edges.

The root losses $R$ total at least $6+2D$. The basic count of a spoke at a vertex of type
$D_i$ is at least two, and at a mixed vertex it is at least one. At $T$ the sum of basic counts is
at least $2t+(t-1)d$ for $t\ge 1$, since each pair in $X$ contains at least $t-1$ labels selected at
$T$. Further, if $t\ge 2$, each spoke from $o$ has to end at a neighbor of $T$, so there is at most
one such spoke. A mixed endpoint would then share a label with $T$ and could not use that
label. {For $t\ge 2$} no mixed vertex is twice used, and if $t=3$ the endpoint must be single. In
general, if a vertex of type $M_i$ is twice used, the only possible spoke at $T$ is $iT$.

Among spokes from $X$ ending at singles or mixed vertices, group the outer endpoints by
the selected label. The three groups have sizes $p_1,p_2,p_3\le 2$, of sum $P$. Their members are
distinct and different groups are completely joined. For each spoke we can count the edges
from the other members of its group to the other groups, and all edges between those two
groups. These counts within $B$ add at least
\[
 \sum_i p_i(p_i-1)(P-p_i)+3p_1p_2p_3\ge H_0(P),\qquad
 (H_0(0),\ldots,H_0(4))=(0,0,0,2,8).
\]
Indeed the distributions at $P=3$ are $(2,1,0),(1,1,1)$, and at $P=4$ they are $(2,2,0),(2,1,1)$,
up to order. For $P\ge 5$ a member of a smallest nonempty group would need four neighbors
in other groups.

A remote edge joins $T$ to a single with label $o$, joins $T$ to a mixed vertex, or joins
complementary types $D_i,M_i$. Write $F$ for the total remote loss. When $f\ge 2$ we have
$d,m\ge 1$ and $F\ge 3$. In fact two remote edges between double vertices each see another
double vertex. If one edge is $TO$ with $M(O)=\{o\}$, then $O$ must meet a double endpoint of
the other edge, giving losses at least two and one, respectively. An edge from $T$ to a mixed
vertex shares a label and precludes a second remote edge.

For $f=3$ we have $D\ge 3$. If all three edges join double vertices, the path argument in
Lemma~\ref{lem:7} gives $D=4$, two vertices of each of two complementary types $D_i,M_i$, and $F\ge 8$.
If one edge is $TO$ and the other two share an endpoint, that endpoint is saturated{, so} $O$
must meet both unshared endpoints. The edge $TO$ loses at least four. Each of the others
loses at least four from the two label edges of the opposite unshared endpoint, $Oo$ and the
edge from $O$ to that opposite endpoint. {This gives} $F\ge 12$. If the other two are disjoint, $D=4$,
$O$ meets an endpoint of each, and there is an edge between the two pairs of endpoints. This
gives $F\ge 4+3+3=10$. {We obtain} $R+F\ge 22$ for $f=3$, and $R+F\ge 24$ unless all remote
endpoints are double.

We now apply these estimates. For $b=6$ necessarily $f=3$ and $R+F$ suffices. When
$b=7$, we need $22$ or $32$ according as $f=2$ or $3$. If $t\ge 2$, let $q\le 1$ count the spokes from $o$.
The total spoke loss is at least $2t+(t-1)d+2g+s+H_0(7-t-g-q)\ge 8+(t-1)d$. For
$(t,q)=(2,0),(2,1),(3,0),(3,1)$ the minima of $2t+2g+H_0(7-t-g-q)$ over nonnegative $g$
with argument in $[0,4]$ are $10,8,10,8$. For $f=2$ we have $R+F\ge 13$ and $d\ge 1$. For $f=3$
the bound $R+F\ge 24$ suffices, and in the exceptional arrangement $d=2$.

Suppose $b=7$, $t\le 1$ and $h\le 1$. Then $h=1$, $N=6$. In fact $t=1$. Otherwise no active
single could carry a label of $X$, since all three vertices of $B$ carrying that label would have
to be active. There would be at most $d+3\le 5$ active vertices, as $2d+m\le 6$ and $m\ge 1$.
Since $T$ is active, at most one active single carries $o$.

If $f=2$, $D=2$, the two double vertices have complementary types. There is one available
single for each label of $X$, and $U\ge 3$. Four active singles would saturate one another,
leaving no edge from the single carrying $o$ to $T${, so} $U=3$. Their triangle adds three, $T$
gives two, and the three spokes at the two double vertices give at least four, as needed.

If $f=2$, $D=3$, we need seven units from spokes. When $U\le 2$ there are at least four
spokes at double vertices, including at least one of type $D_i$ since $N=6$ and $m\le 2$. Together
with $T$ these give seven. For $U=3$ the basic count is at least five. If all three singles
carry labels in $X$, $H_0(P)$ adds at least two. Otherwise the active single $O$ at $o$ meets $T$ and
the other two singles. Each of the latter two spokes counts $TO$, giving the two units. For
$f=2$, $D=4$ we have $U\le 1$ and the basic counts suffice.

If $f=3$, $D=3$, two double vertices have one type and the third the complementary type.
If the repeated type is $M_i$, every spoke at a double vertex has basic count at least two, as
does the spoke at $T$. There are at least four such spokes, since $9-2D=3$. If the repeated
type is $D_i$, there is no single at $j,l$ and just one at $i${, so} $U\le 2$ and at least two of the
four or more spokes at double vertices end at type $D_i$. Including $T$ gives at least eight.
For $f=3$, $D=4$, all vertices of $B$ are active, and $T$ and the five spokes at double vertices
contribute at least eight. If all remote endpoints are double, the unique single carries $o$ and
must meet both vertices of type $D_i$, although at least one is already adjacent to two vertices
of type $M_i$. This excludes the exceptional arrangement.

We next handle $h\ge 2$, with $b\ge 7$ and $t\le 1$ if $b=7$. Suppose two vertices of type $D_i$
are twice used. Both $j$ and $l$ are saturated. Apart from $T$ and those two vertices, every
active vertex carries a nonempty subset of $\{i,o\}$ and meets both twice used vertices. There
is at most one such extra vertex. Otherwise a spoke at either twice used vertex would have
basic count three and two more units from the other twice used vertex to the extra vertices.
There is at least one by the conditions on $b,t$. {It follows that} the four spokes at the two vertices of
type $D_i$ each lose at least four. If the extra vertex is twice used then $t\le 1$, so always $b\le 8$.
For $b=7$ use $R\ge 10$ and spoke loss at least sixteen, adding $F\ge 8$ if $f=3$. For $b=8$ we
need $t=3$, giving at least ten more at $T$, enough even for $f=3$ after adding $F$.

Suppose instead two vertices of type $M_i$ are twice used. The previous case allows us to
exclude any repeated twice used type $D_i$. Now $t\le 1$ and $i$ is saturated. Every other active
vertex apart from $T$ selecting $j$ or $l$ carries a subset of $\{j,l\}$ and meets both twice used
vertices. Let $\beta\le 2$ be their number. There is at most one additional spoke from $o$, so $\beta\ge 1$.

For $\beta=2$ there is no additional spoke from $o$. Indeed, each spoke at the twice used
mixed vertices already loses four, two from the basic count and two from the other mixed
vertex to the $\beta$ vertices. An additional endpoint at $o$ cannot meet either of the latter, so
it must carry all their selected labels. They would have to select a common label, say $j$,
already saturated by $v,T$ and those two vertices. If $\beta=1$ and this vertex is twice used, an
additional spoke from $o$ can only end at a single, which would have to meet the saturated
twice used vertex of type $D_i$.

It follows that $b\le 8$. If $b=7$, then $f\ge 2$, $R\ge 12$ and the four spokes at the mixed
vertices each lose at least $2+\beta\ge 3$. For $f=3$ add $F\ge 8$. If $b=8$, necessarily $t=1$, $\beta=2$,
with one twice used vertex of type $D_i$ and one vertex selecting a single spoke. The latter
cannot also have type $D_i$, since a spoke at the twice used vertex of that type would lose at
least $3+2=5${, so} it is single. Both vertices of type $M_i$ and the twice used vertex of
type $D_i$ are saturated. No further complementary pair is possible, since $i$ and one of $j,l$ are
saturated and no third vertex of type $M_i$ exists. A remote edge from $T$ to a single carrying
$o$ cannot conflict with an edge joining the saturated complementary types. {We get} $f\le 2$, and
$L\ge 12+16+4=32$.

If no twice used type is repeated, there is one twice used vertex of each of the complementary
types $D_i,M_i$, and only $iT$ is possible at $T$. All other active vertices have their labels
contained in one of the two complementary pairs. The two sides are completely joined, with
at most two active vertices on each side. {This gives} $b\le 7$. Equality requires $t=1$ and two
active vertices with three spokes on each side. Each side has a label sending out two spokes.
For each of these four spokes the other endpoint at the same label supplies its two edges to
the opposite side. These eight units, the root count of at least ten, the basic count of six at
the twice used vertices and two at $T$ give twenty-six. For $f=3$ we again add at least eight.

It remains to examine $b\ge 8$ with at most one twice used vertex. Suppose first $h=0$.
The formula for $b$ forces $b=8$, $t=3$, $N=6$. If a spoke starts at $o$, its endpoint $O$ is single
and meets $T$. Among the four remaining active vertices, $O$ must meet all those lacking $o$.
Exactly two are therefore mixed and two lack $o$, say $z,z'$. Each of the spokes at $z,z'$ counts
$TO$. The spoke at $T$ from its selected label counts $Oz$ or $Oz'$, respectively. These four units
are disjoint from the count $H_0$. {We obtain} $L\ge (10+2d)+F+(6+2d)+2+2g+4+H_0(4-g)$.
This suffices for $f=1$. For $f=2$ we have $d\ge 1$. If $d=1$, then $g\le 1$ and the bound is at
least $26+3+4$. If $d=2$ it suffices directly. For $f=3$, $d=2$, $O$ is the unique single, $g=2$
and the bound is at least $42$. For $f=3$, $d=1$ the only possibility is $TO$ and two edges from
a vertex of type $D_i$ to two of type $M_i$. To conflict with both, $O$ would have to meet both
mixed vertices, but it is saturated.

If no spoke starts at $o$, all five active vertices other than $T$ select labels in $X$. The six
positions at $X$ give $g\le 1$, while $P\le 4$ forces $g=1$. All positions are used and $d=1$. {Then}
$L\ge (8+2m)+F+8+2+m+H_0(4)=26+3m+F$. This suffices for $f\le 2$, using $m\ge 1$
when $f=2$. For $f=3$ two remote edges must join a vertex of type $D_i$ to two of type $M_i$,
with the third from $T$ to a single at $o$. {So} $m=2$. Both mixed vertices select $i$ and must
meet the remaining two active singles at $j,l$. Neither has room to meet the vertex of type
$D_i$.

We are left with $h=1$. Then $t\ge 2$, so the twice used vertex $z$ has type $D_i$. Besides $T,z$,
each of $j,l$ has room for one further spoke endpoint, denoted by $w_j,w_l$ when present. Let $\alpha$
be their number. If both exist, neither carries the other's selected label since each label has
just one position left and there is no second twice used vertex{, so} $w_jw_l$ is forced.

The remaining active vertices select $i$ or $o$, carry subsets of $\{i,o\}$ and meet $z$. Write $\beta$
for their number and denote them by $Y_i$ or $Y_o$ according to the label selected, allowing two
distinct $Y_i$. There is at most one $Y_o$, and it meets $T$. We have $b=t+2+\alpha+\beta$, $\alpha,\beta\le 2$
and $\alpha+\beta\ge 3$.

Suppose $\alpha=\beta=2$. With two vertices $Y_i$, the label $i$ is saturated. Each of $w_j,w_l$ must
meet both $Y_i$ and the other $w$-vertex, and both $Y_i$ meet $z$. These four vertices are therefore
single. All positions at $X$ are used, so there is no mixed vertex and $f\le 1$. Each spoke at
$z$ loses at least four, two in its basic count and two from the corresponding $w$-vertex to
both $Y_i$. Each spoke at a $w$-vertex counts the four edges from $z$ and the other $w$-vertex to
both $Y_i$. Adding $R\ge 8$ and at least five or eight at $T$ gives at least $29$ or $32$ for $b=8$ or $9$,
respectively.

If instead there is one $Y_i$ and one $Y_o$, each spoke at $z$ counts, besides two basic units, $TY_o$
and all edges from the corresponding $w$-vertex to the two $Y$-vertices. Each $w$-vertex can
{therefore} meet at most one $Y$-vertex. It has to carry one of $i,o$ and meet the vertex selecting
the other. Both cannot carry $i$, since $i$ already meets $v,T,Y_i$.

If both carry $o$, that label is saturated and $Y_i$ is single. The only possible mixed vertex
complementary to $z$ is $Y_o$, and $TY_o$ already exists. If $zY_o$ is remote then $Y_o$ carries $i$ as well
as $o$, so $TY_o$ shares a label and cannot also be remote. No other complementary pair is
possible. {So} $f\le 1$. We have $R\ge 12$, the spokes at $z$ contribute eight, and each spoke at
a $w$-vertex has its basic count, $zY_i$ and the edge from the other $w$-vertex to $Y_i$. Adding five
or eight at $T$ suffices.

If $w_j$ carries $i$ and $w_l$ carries $o$, then $Tj$ cannot be selected. Its basic count is already four
and $w_jY_o$ contributes again. {This gives} $t=2$ and $Ti,Tl$ each lose at least three. The spokes at $z$
contribute eight together. The spoke at $w_j$ counts $vi,Ti,zY_o,TY_o$, and that at $w_l$ counts a
basic unit and $zY_i$. The spoke losses total at least twenty. We have $R\ge 12$, and for $f=3$
we have $R+F\ge 22$, as needed.

Now suppose $\alpha+\beta=3$, so $b=8$, $t=3$. If $\alpha=2$, then $w_j$ cannot carry $i$. Otherwise
$j$ is itself a center with common neighbors $v,T,w_j$ with $i$ and $v,T,z$ with $l$, covered by
Lemma~\ref{lem:6}. Likewise $w_l$ cannot carry $i$. If the only $Y$-vertex is $Y_o$, then it is single. {In this case the}
basic count for $Tj$ is at least three and it also counts $zY_o${, so} $w_jY_o$ is impossible, forcing
$w_j$ to carry $o$. Similarly $w_l$ carries $o$. There is no complementary pair, so $f\le 1$. The root
contribution of twelve, eight at $T$ and four at $z$ suffice.

If the only $Y$-vertex is $Y_i$, it meets $z,w_j,w_l$ and is single. Each spoke at $z$ loses at least
three, including the edge from the corresponding $w$-vertex to $Y_i$. The counts $R\ge 8$, eight at
$T$ and six at $z$ suffice for $f=1$. For $f\ge 2$, since $j,l$ are saturated, only $z$ can pair with a
vertex $y$ of type $M_i$. {Then} $f=2$ and $R\ge 10$. Each spoke at a $w$-vertex counts the edges
to $Y_i$ from $z$ and from the other $w$-vertex. The spoke at $Y_i$ counts $w_jw_l$ and $zy$. Therefore
$L\ge 10+3+8+6+4+2=33$.

Finally let $\alpha=1$, $\beta=2$, with $w_j$ present. With two $Y_i$ the vertex $w_j$ cannot carry $i$,
so both $Y_i$ meet $z,w_j$. The two spokes at $z$ contribute at least six together from the four
basic units and the two edges from $w_j$ to the $Y_i$. {Writing $Y_i,Y_i'$ for these vertices,
the spoke $iY_i$ counts $Y_i'z$ and $Y_i'w_j$, and $iY_i'$ counts $Y_i z$ and $Y_i w_j$.}
The spoke at $w_j$ counts both edges from $z$ to the {two $Y$-vertices}. {So} the
spoke contribution is at least $8+6+4+2=20$. For $f=1,2,3$ we have $R+F\ge 8,13,22$,
respectively.

With one $Y_i$ and one $Y_o$, the latter is single. As above the loss of $Tj$ forces $w_j$ to carry
$o$, so it meets $Y_i$. There is no vertex of type $D_j$, since otherwise $Tl$ has basic count at
least four and counts $zY_o$ as well. The label $j$ is saturated. The sole possible remote edge
between double vertices is $zY_i$, so $f\le 2$. The two spokes at $z$ contribute at least seven,
counting four basic units, $TY_o$ twice and $w_jY_i$ once. The spoke at $w_j$ counts its basic
unit and $zY_i$. For $f=1$ use $R\ge 10$. For $f=2$ a vertex of type $M_i$ is necessary, giving
$L\ge 12+3+8+7+2=32$. This finishes the proof for $r=4$.
\end{proof}

It remains to deal with $r=3$. We call a vertex $v$ with $p(v)=3$ a \emph{triple vertex}. The
notation for a center used above is no longer in force. We first remove the possibility of a
triangle through a triple vertex.

\begin{lemma}\label{lem:9}
If $r=3$ and some triple vertex lies in a triangle, then $L\ge10k-108$.
\end{lemma}
\begin{proof}
We may take $k\ge13$. At least one edge of the triangle is selected. Denote the triangle
by $uvw$, and the pairs of neighbors outside the triangle of $u,v,w$ by $X,Y,Z$, respectively.

Suppose first $uv,uw$ are selected. Since both have loss at most four, Lemma~\ref{lem:1} makes
$X,Y,Z$ pairwise disjoint, $X$ independent and $X$ anticomplete to $Y\cup Z$. An edge with both
ends outside the triangle that avoids $X$ must run between $Y$ and $Z$ to conflict with $uv,uw$.
If $vw$ is selected too, no edge joins $Y$ to $Z$, and an edge meeting $X$ with both ends outside
the triangle cannot conflict with $vw$. This gives $k\le6$.

{So} $vw$ is unselected. If a selected edge joins $u$ to $X$, it excludes all edges between $Y,Z$
from $Q$. Apart from $uv,uw$ and at most four edges from $v,w$ to $Y,Z$, all selected edges
then meet $X$, giving $k\le2+4+6=12$. Otherwise we may take $v$ to be the triple vertex.
Both edges from $v$ to $Y$ are selected. Let $t$ count the selected edges from $w$ to $Z$ and $j$
those between $Y,Z$. The outer endpoint of any selected edge from $X$ avoiding the triangle
must meet both vertices of $Y$ and the $t$ specified vertices of $Z$. It can meet at most $2-t$
vertices of $X$. At most $3-\lceil j/2\rceil$ such outer endpoints are possible since one member of $Y$
has at least $\lceil j/2\rceil$ edges to $Z$. {This gives} $k\le4+t+j+(2-t)(3-\lceil j/2\rceil)\le10$ for $0\le t\le2$
and $0\le j\le4$.

We can now suppose that only $uv$ is selected on the triangle and $v$ is a triple vertex.
Both edges from $v$ to $Y$ are selected. Let $a\in\{0,1,2\}$ count the selected edges from $u$ to $X$.
The five vertices of $X\cup Y\cup\{w\}$ are distinct and independent. Every remaining selected
edge has exactly one end in this set. Call the edges from $X$ and $Y$ among them \emph{spokes}. Let
their respective numbers be $x,y$ and their outer endpoint sets $T_X,T_Y$ of sizes $l,h$. At most
two further edges leave $w$, so $k\le5+a+x+y$, $x\le6-a$ and $y\le4$. Each vertex of $T_X$
meets all of $Y$, {so} $l\le3$ and $x\le2l$. Similarly each vertex of $T_Y$ meets the $a$ specified
vertices of $X$. The minimum number $F(t)$ of ordered pairs of distinct spokes at the same
inner vertex for $t$ spokes on one side is obtained by splitting them as evenly as possible. For
$t=0,\ldots,6$ the values are $0,0,0,2,4,8,12$.

The edge $uv$ loses four. Each selected edge from $v$ to $Y$ counts $uw$ and the $l$ edges to
$T_X$ from the other member of $Y$. Each selected edge from $u$ to $X$ counts $vw$. This gives
$6+2l+a$. Each ordered pair of $X$-spokes at the same inner vertex gives two units from the
two edges joining the second outer endpoint to $Y$. At the $x-l$ outer endpoints used twice
we also count, for each spoke, the edge from $u$ to the other inner endpoint. Ordered pairs
on the $Y$ side give at least $aF(y)$. {In total,} $L\ge6+a+2x+2F(x)+aF(y)$.

For $a=0$ use $8x-2F(x)\le24$ and $10y\le40$ to obtain $10k-L\le108$. For $a=1$, the
selected edge from $u$ to $X$ also counts the edges from the other member of $X$ to the $x-l$
outer endpoints used twice. At least $\max\{0,y+2l-6\}$ of the $Y$-spokes end in $T_X$, by
capacity at $Y$. For such a spoke $y_i z$, writing $y_j$ for the other member of $Y$, count $vy_j$ and
the $l-1$ edges from $y_j$ to $T_X\setminus\{z\}$. These differ from the edges to $X$ counted above. We can
therefore add $D=x-l+l\max\{0,y+2l-6\}$. We need $8x-2F(x)+10y-F(y)\le55+D$.
The left side is at most $24+28$ for $y\le3$, and at most $16+36$ for $y=4$, $x\le2$. Otherwise
$l\ge2$, $D\ge5$ and the left side is at most $24+36$.

For $a=2$ symmetry gives $2h$ more from the edges from $u$ to $X$ and $2(y-h)$ from the
$Y$-spokes. {We obtain} $L\ge8+2x+2y+2F(x)+2F(y)$. We need $8x-2F(x)+8y-2F(y)\le46$.
Since $x,y\le4$, the left side is at most $24+20$ except at $x=y=4$, where two more units
of loss suffice. Choose $z\in T_X$ used twice, possible since $l\le3$, and $z'\in T_Y\setminus\{z\}$, possible
since $h\ge2$. For each spoke $x_i z$ count the edge from the other member of $X$ to $z'$. These
contributions are new, as required.
\end{proof}

We may {now} assume that the neighborhood of every triple vertex is independent.
Fix such a vertex $v$. Its three selected neighbors form a set $R$, and $o$ denotes the fourth
neighbor. Set $J=G-N[v]$. For $z\in V(J)$ write $M(z)=N(z)\cap R$ and $m(z)=|M(z)|$. In
this discussion only the members of $R$ are labels. The selected edges at $v$ are root edges,
those from $N(v)$ to $J$ are spokes and those in $J$ are remote edges. Denote the number of
remote edges by $f_v$.

\begin{lemma}\label{lem:10}
If $r=3$ and every triple vertex has {an} independent neighborhood, then $f_v\le4$ for
every triple vertex $v$. Consequently $k\le15$.
\end{lemma}
\begin{proof}
For a remote edge $xy$ we have $M(x)\cup M(y)=R$. Each vertex $z$ of $J$ has degree at
most $4-m(z)$ in $J$. Counting the available positions at $R$ and then the losses at the three
root edges gives $\sum_{z\in V(J)}m(z)=9$ and $\sum_{z\in V(J)}m(z)(m(z)-1)\le12$. Indeed, for distinct
$a,b\in M(z)$ the edge $bz$ counts for $va$. For every remote edge $xy$, $R\subseteq Z(xy)$. Any other
neighbor $z$ of either end in $J$ therefore contributes $m(z)$ to the loss. If the endpoints share
a label, no such $z$ with $m(z)>0$ is allowed.

Suppose we have {at least} five remote edges and fix five of them. At most two vertices carry three
labels. If there are two then no vertex has two labels, and every remote edge must meet
one of those two vertices, each of degree at most one in $J$. If a chosen remote edge $xy$
has $m(x)=3$, we can {therefore} assume $x$ is unique. The other four edges have positive label
counts at both ends. None can join two vertices with two labels, since their label sets would
intersect and they could not conflict with the other three{, so} each joins a double vertex
to a single vertex. At least two of each are needed by the degree bounds in $J$. Just six label
positions remain, so there are exactly two of each, forming a $4$-cycle.

The vertex $y$ cannot lie on this cycle, since it would share a label with $x$ and have another
neighbor with a label. {It follows that} $m(y)=0$. To conflict with the four edges, $y$ must meet both
single vertices of the cycle, as the double vertices are saturated. For any cycle edge the
other two cycle vertices contribute their three edges to $R$ and their mutual edge. The edge
from $y$ to the other single contributes a fifth unit, a contradiction.

We are left with five edges whose endpoints carry at most two labels each. Again each
joins a double vertex to a single vertex. If a single vertex lies on three of the edges, then the
loss of each is already four from the other two double neighbors. No double neighbor can
meet another endpoint of the remaining two edges. The single vertex is saturated in $J$, so
conflict with all three edges is impossible.

The five edges now form a bipartite graph of maximum degree two. There must be at
least three vertices on each side, {so there are} exactly three of each by the nine positions. We have
either a $4$-cycle and a disjoint edge or a path on six vertices. The cycle edges already have
loss four, precluding any connection to the other edge. Write the path as $D_1C_1D_2C_2D_3C_3$,
with the $D_i$ double. Since $D_2,D_3$ are saturated, conflict of $C_1D_2$ with $D_3C_3$ forces $C_1C_3$.
Now $C_1$ is saturated and conflict of $D_1C_1$ with $C_2D_3$ forces $D_1C_2$. The loss of $C_2D_2$ includes
the five edges from $D_1,D_3,C_1$ to $R$, a contradiction.

Since $N(v)$ is independent, $k=\sum_{u\in N(v)}p(u)+f_v\le12+4=16$. Equality would make
every neighbor of every triple vertex a triple vertex. The component containing $v$ would
consist entirely of triple vertices and would contain all selected edges, as they pairwise
conflict. But three does not divide $2k=32$.
\end{proof}

To analyze the largest remaining cliques, let $A,B,C$ now denote the sets of vertices
with $p=3,2,1$, respectively, with sizes $a,b,c$. Put $S=A\cup B\cup C$, $P=(S,Q)$ and
$\sigma(x)=\sum_{u\in N(x)}p(u)$. Counting the endpoints of the selected edges gives $3a+2b+c=2k$.
{For each $v\in A$ with $N(v)$ independent,} we have $\sigma(v)=k-f_v$. For $e=xy\in Q$ put
$\rho(e)=\sigma(x)+\sigma(y)-p(x)-p(y)-(k-1)$. As in Lemma~\ref{lem:2}, the six positions at $x,y$ other
than the endpoints of $e$ meet all other selected edges. Counting the second endpoint of each
selected edge within $Z(e)$ and the repeated positions gives the exact identity
\[
0\le\rho(e)=|Q\cap E(G[Z(e)])|+\sum_{z\in N(x)\cap N(y)}p(z)\le\ell(e).
\]
When $\rho(e)=0$, the indicator of $Z(e)$ vanishes at $x,y$ and takes opposite values at the ends
of every other selected edge. In particular, if $P$ is connected and $z\in B$ has selected edges
$zx,zy$ with $\rho(zx)=\rho(zy)=0$, then $z$ has no other neighbor in $S$. Indeed, the indicators
differ at $x,y$ and both alternate along every edge of $P-z$. Each component of $P-z$
contains $x$ or $y${, so} the indicators differ everywhere on $S\setminus\{z\}$, whereas a third neighbor
would belong to both sets.

\begin{lemma}\label{lem:11}
If $r=3$ and $k=15$, then $L\ge42$.
\end{lemma}
\begin{proof}
By Lemmas~\ref{lem:9} and~\ref{lem:10} we may suppose $\sigma(v)\ge11$ for every $v\in A$, with $N(v)$
independent. Each such vertex has at least three neighbors in $A$ and any other neighbor lies
in $B$. {Then} $G[A]$ is triangle-free with minimum degree at least three, so $6\le a\le10$.

If $a=6$, the disjoint neighborhoods in $A$ of two adjacent vertices give $G[A]=K_{3,3}$. Each
vertex of $A$ has one neighbor in $B$, and these six neighbors are distinct. Opposite sides
cannot share a neighbor, by independence of neighborhoods at $A$. If two vertices on the
same side share one, an internal selected edge at either belongs to a further $4$-cycle besides
the four in $K_{3,3}$. {It follows that} $b=6$, $c=0$. The ends of any edge outside $A$ together see at most
two vertices in $A$. These cannot cover all selected edges in $A$. If they are on one side, the
remaining vertex on that side still has a selected edge in $A$. If they are on opposite sides,
any remaining vertex has at least two selected edges in $A$ and at most one goes to the
specified opposite vertex{, so} no selected edge lies outside $A$, contradicting $p=2$ on $B$.

If $a=7$, then $G[A]$ is bipartite. A shortest odd cycle of length five would have no chord,
and the two remaining vertices could each meet at most two of its vertices, insufficient for
minimum degree three. A shortest odd cycle of length seven would have no chord either.
{It follows that} $G[A]=K_{3,4}$. Every edge there lies on six $4$-cycles and so cannot be selected, a
contradiction. If $a=10$, then $A$ forms a $4$-regular component with twenty edges, and each
conflict degree is at most nineteen.

For $a\ge8$, suppose $z\in C$ has selected edge $zt$. Then $t\in B${, since no vertex of $C$
meets $A$ and an edge within $C$ would supply at most twelve of the fourteen required incidences}.
The three positions at $t$
other than $z$ supply at most nine toward the fourteen required incidences. The other three
neighbors of $z$ lie outside $A$ and must supply at least five, so at least two lie in $B$. This
gives $b\ge3$, contrary to $2b+c\le6$. The only possibility is therefore $a=8$, $b=3$, $c=0$.

We show that $P$ is connected. Each vertex of $A$ has at least two incident edges in $P[A]$.
If two components meet $A$, take an edge of $P[A]$ in each. Each endpoint of the first has at
most one unselected incident edge. All selected edges outside its component must therefore
meet at most two vertices and number at most six. Applying the same argument to the
other component gives $k\le12$. A component avoiding $A$ would have to be a triangle on $B$.
To conflict with all three edges of that triangle, both endpoints of every edge of $P[A]$ would
have to meet $B$. This requires eight edges to $B$, which has only six positions left.

Only vertices of $B$ can have neighbors outside $S$. Every $z\in B$ has at least three
neighbors in $S$. Otherwise $\sigma(z)\le6$. A selected edge from $z$ to $A$ would require $\sigma(z)\ge7$ by
nonnegativity of $\rho$. If both selected neighbors lie in $B$, then $\sigma(z)=4$ and even a neighbor
of sum twelve could not suffice. Since the edge cut of $S$ has even size, it has size zero or two.
If zero, $G[S]$ has twenty-two edges, so $d_H(e)\le21$ and $L\ge45$.

Write $B=\{s,t,u\}$, with $s,t$ each having a neighbor outside $S$. Put $j=|E(G[B])|$. The
degrees in $G[S]$ of the three vertices sum to ten. Since every vertex of $A$ meets at most
one of them, $10-2j\le8$, so $j\ge1$. Neither $s$ nor $t$ can meet both other members of $B$.
Otherwise, say $\sigma(s)=7$. Its neighbor in $A$ has sum eleven, so the edge to it cannot be
selected. Both edges to $B$ would then be selected, but $st$ is impossible since $\sigma(t)\le9$.

If $j=2$, the edges are $su,tu$ with $\sigma(s)=\sigma(t)=8$ and $\sigma(u)=10$. Every neighbor of $s$ in
$A$ has sum eleven{, so} both selected edges at $s$ have $\rho=0$, contradicting the indicator
argument above. If $st$ is the only edge, it cannot be selected, and the same argument applies.

We may assume $su$ is the only edge. Now $\sigma(s)=8$ and $su$ must be selected to avoid two
zero values of $\rho$ at $s$. Write $sx$ for its other selected edge and $x'$ for its third neighbor in
$S$. Both $x,x'$ lie in $A$. Since $\sigma(x)=11$, $\rho(sx)=0$. The indicator of $Z(sx)$ two-colors $P[A]$,
with value one at $x'$ and the three neighbors of $x$ in $A$. These four vertices are distinct as $x$
lies in no triangle.

There are eight edges between $A$ and $B$, so $G[A]$ is cubic. Four of the eight are selected
since $su$ is the only selected edge within $B$. {Then} $P[A]$ has ten edges and $G[A]$ has two
additional edges. One additional edge is incident with $x$ and crosses the two classes of size
four. In a regular graph two equal classes span equal numbers of edges, so both additional
edges cross. {Therefore} $G[A]$ is $K_{4,4}$ minus a perfect matching.

Each of $t,u$ has three independent neighbors in $A$. Any independent triple in this graph
lies on one side since each vertex misses just one opposite vertex. The two triples are disjoint
and avoid $x,x'${, so} each occupies a different side. The indicator of $Z(sx)$ is zero at $t$, so
both selected neighbors of $t$ have value one. The neighbors of $u$ in $A$ are therefore the three
vertices on the side of $x$ other than $x$ itself, precisely the neighbors of $x'$ in $A$. Consequently
$N(u)=N(x')$. A selected edge $x'y$ within $A$ lies on two $4$-cycles in $G[A]$ and three more
through $u$ using the other three common neighbors. This gives loss at least five, the final
contradiction.
\end{proof}

For $k=13,14$ we first dispose of the possibility of four remote edges. We return locally
to $R,o,J,M,m$ from Lemma~\ref{lem:10}. In the next proof $C_i,D_i,T$ denote individual vertices with
one, two and three labels, respectively. The letters $C_i$ and $D_i$ distinguish vertices even when
their label sets agree.

\begin{lemma}\label{lem:12}
If $r=3$, $k\in\{13,14\}$ and $f_v=4$ at a triple vertex $v$, then $L\ge10k-108$.
\end{lemma}
\begin{proof}
We may suppose no triple vertex is in a triangle. There are $s=k-7$ spokes from
$R\cup\{o\}$ to $J$, at most two from each label and at most three from $o$. We first count losses
in the subgraph consisting of the three root edges, the four remote edges, their forced
connections in $J$ and the relevant edges to $R$. Whenever we add a spoke $oz$, its loss includes
the $m(z)$ edges from $v$ to $M(z)$, and $oz$ itself counts for every corresponding root edge.
These $2m(z)$ units are new. In a connected component of remote edges alternating between
single and double vertices, all singles have the same label, say $i$, and all doubles the other
two labels $j,l$.

Suppose $T$ lies on a remote edge $Ty$. As in Lemma~\ref{lem:10}, a second vertex with three labels
would exclude double vertices, allowing at most two remote edges. The other three remote
edges therefore join singles to doubles, since an overlap of positive label sets would prevent
conflict with the others. The remaining six label positions require exactly two doubles and
two singles. One double has insufficient degree, and three would use all positions{, so} the
three edges form a path. {Also} $m(y)=0$, since otherwise the ends of $Ty$ share a label
and cannot {conflict with the edges of the path}.

If no vertex with three labels is on a remote edge, all four go between singles and doubles.
Their maximum degree is two. Indeed, three at a single vertex already give loss four on
each, from the other two double neighbors, so the single is saturated and no double on these
edges can meet a further vertex with a positive number of labels. The fourth edge cannot
conflict with all three. {Four doubles would require at least two singles, using at least ten
of the nine available label positions.} The nine positions allow two or three doubles among the endpoints,
and at most four or three singles, respectively. {There are at most six endpoints.} The possibilities are a $4$-cycle, a four-edge
path, a three-edge path and a single edge, or two two-edge paths.

The last possibility is impossible. If both middle vertices are double, they are saturated.
All four edges between the two pairs of single leaves are forced. Each remote edge then
counts the three other singles' edges to their labels and the two edges from the other leaf on
its side to the opposite leaves. If one middle vertex is double and the other single, each leaf
at the double middle vertex must meet the single middle vertex. Otherwise it must meet
both opposite double leaves, which together with the other leaf on its side give five units.
But the single middle vertex has just one position left. Two single middle vertices would
require four doubles.

Consider next the path $D_1C_1D_2C_2$ and a separate edge. The vertex $D_2$ is saturated. If
the edge is $Ty$, then $T$ has no other neighbor in $J$, so $y$ must meet $C_1,C_2$. If it is $D_3C_3$,
then $C_1$ must meet one endpoint. As $Z(C_1D_2)$ already contains three edges to $R$ from
$D_1,C_2$, only $C_1C_3$ is possible. The edge $C_2C_3$ would then add a fifth unit to the same loss,
so $C_2D_3$ is forced.

For clarity we give all the local counts. Each digit in a string is the value of the right-hand
side of Lemma~\ref{lem:1} for one edge using only the specified subgraph, and so is a lower bound in
$G$. Root edges are ordered by $i,j,l$, remote edges in path order followed by the separate edge.
In the final column we list the edges to $R$ at $D_1,C_1,D_2,C_2$ and the two remaining vertices
in the order displayed, sorting the labels at a vertex by $i,j,l$. A dash means that there is no
label. In the last two rows the label indicated is that of $C_3$, with $j,l$ interchangeable.
\[
\begin{array}{lccc}
\text{Separate edge} & \text{Roots} & \text{Remote edges} & \text{Edges to }R\\
Ty & 244 & 2422 & 44,3,44,3,444,\text{--}\\
D_3C_3\ (i) & 133 & 3432 & 44,5,55,3,44,5\\
D_3C_3\ (j) & 223 & 3432 & 43,3,44,5,63,2
\end{array}
\]
These entries follow by counting inside $Z$ as in Lemma~\ref{lem:1}. For example, for $C_3j$ in the
last row, $Z$ contains $v,D_1,D_2,C_1,D_3$ and the internal edges are $C_1D_1,C_1D_2$. All nine label
positions are used in each row. In the first row the roots and remote edges contribute twenty
and every spoke from $R$ at least three, giving $L\ge20+3(s-3)$. In the other rows the first
two counts total nineteen. Since $C_1,D_2$ are saturated and miss $o$, a spoke from $o$ conflicting
with $C_1D_2$ must end at $D_1,C_2$ or $C_3${, so} each spoke contributes at least two, including
root increments, giving $L\ge19+2s$. Both bounds suffice for $s=6,7$.

It remains to examine the cycle and the four-edge paths. On the path $D_1C_1D_2C_2D_3$,
conflict between the end edges cannot use $C_1C_2$, since $C_1D_2$ would have a common neighbor
as well as the two edges from $D_1$ to $R$. Nor can it use $D_1C_2$ or $D_3C_1$, since a single would
then meet three doubles and its edge to $D_2$ would lose at least $2+2+1$. {So} $D_1D_3$ is
forced. On $C_1D_1C_2D_2C_3$ both doubles are saturated, forcing $C_1C_3$. In the following counts
the endpoint groups are in the order of first occurrence in the first column.
\[
\begin{array}{lccc}
\text{Remote edges in order} & \text{Roots} & \text{Remote losses} & \text{Edges to }R\\
C_1D_1C_2D_2C_1 & 022 & 4444 & 2,44,2,44\\
D_1C_1D_2C_2D_3 & 044 & 4334 & 88,1,66,1,88\\
C_1D_1C_2D_2C_3 & 122 & 2332 & 5,33,3,33,5
\end{array}
\]
For instance, in the last row $C_2i$ counts $C_1C_3,C_1D_1,C_3D_2$, while $D_1j$ counts $vl,D_2l,D_2C_2$.
In the middle row all six positions at $j,l$ outside $v$ are used and none of their edges to the
doubles can be selected. This gives $s\le2+3=5$, impossible.

In the first and last rows each double on the displayed graph can support at most one
spoke, since it already has two selected edges. Each displayed single has room for at most
one further neighbor. Call a spoke $ow$ \emph{external} if $w$ is not a displayed single. Since the
doubles are saturated, for each displayed single at least one of $o,w$ must meet it in order
to see its remote edges. If $o$ misses a single there is room for at most one such $w$, and if $o$
meets all singles it has room for at most one external spoke. Further, if $jD$ is a spoke at a
displayed double, each external spoke $ow$ must have $j\in M(w)$, since $D$ is saturated and $oj$
is absent.

For the cycle let $a_0,c_0$ count spokes at the two doubles and the two singles, respectively,
including any from $o$. Both numbers are at most two. Each label has one position left, and
there is at most one external spoke, giving $a_0+c_0\ge s-4$. The first two counts total twenty.
Each spoke at a double adds at least four and each at a single at least two, enough for $s=6$.
For $s=7$ we have $a_0+c_0\ge3$ and $a_0\ge1$. Without an external spoke we need $a_0=c_0=2$,
giving twelve more. With an external spoke $ow$, $m(w)>0$. Each remote edge already loses
four, so no displayed single can meet $w$. {Therefore} $o$ meets both singles. Now $iC_1$ counts both
edges from $C_2$ to the doubles and also $vo,C_2o$. The edge $oC_1$ counts $vi,C_2i$ and both edges
from $C_2$ to the doubles. The same applies to $C_2$. {We obtain} $L\ge20+4(a_0+c_0)\ge32$.

For the path with single endpoints, let $a_0$ count spokes to the two doubles, $c_0$ indicate
selection of $iC_2$, $u$ count spokes from $j,l$ to other vertices and $q$ count spokes from $o$. By
the last row, $s=a_0+c_0+u+q$, where $a_0\le2$, $u\le2$ and $q\le3$. Also $c_0+u\le2$. Indeed,
if $iC_2$ is selected, $i$ is saturated and $C_2$ carries only $i$, so all $u$ outer endpoints must meet
$C_2$. It has just one position left. Two spokes would have a common endpoint carrying $j,l$,
adding two units to the three already counted for $C_2D_1$.

Since $s\ge6$, we have $a_0\ge1$. Every spoke from $o$ therefore ends at a vertex with at least
one label and contributes at least two with the root increment. {This gives} $L\ge15+3(a_0+c_0)+2q$.
For $s=6$ this suffices since $a_0+c_0+q\ge4$. For $s=7$ we have $a_0=2$, $c_0+u=2$, $q=3$. At
most one spoke from $o$ is external. Since $p(o)=3$, its neighborhood is independent and it
cannot meet both $C_1,C_3${, so} it meets $C_2$ by a selected edge, giving $p(C_2)=3$, $c_0=0$
and $u=2$. Each of $j,l$ sends one spoke away from the doubles, so their two spokes to the
doubles come one from each label. The unique external spoke $ow$ must then have both $j,l$
in $M(w)$. {Therefore} the other two spokes are $jw,lw$. The former counts $vl,D_1l,D_2l$, and the
latter has the symmetric count. Consequently $L\ge15+6+6+6=33$.
\end{proof}

We can now use the endpoint counts to treat cliques of order fourteen.

\begin{lemma}\label{lem:13}
If $r=3$ and $k=14$, then $L\ge32$.
\end{lemma}
\begin{proof}
By Lemmas~\ref{lem:9}, \ref{lem:10} and~\ref{lem:12}, we may assume that every vertex of $A$ has {an} independent
neighborhood and $\sigma(v)\ge11$ for $v\in A$. {Then} every such vertex has at least three neighbors
in $A$ and any remaining neighbor lies in $B$. It follows that $6\le a\le9$. As in Lemma~\ref{lem:11}, if
$a=6$, then $G[A]=K_{3,3}$ and the six remaining neighbors must be distinct members of $B$,
contrary to $2b+c=10$. If $a=7$, the same argument as in that lemma gives $G[A]=K_{3,4}$.
No edge of this graph can be selected since each lies on six $4$-cycles, whereas each vertex of
$A$ has at least two selected edges within $A$.

If $a=9$, the only remaining endpoint is a single vertex of $C$, which cannot be adjacent
to $A${, so} $a=8$ and $2b+c=4$. Suppose $x\in C$ and let $xy$ be selected. No neighbor of $x$
belongs to $A$. When $b=0$, the three positions at $x$ other than $y$ contribute at most three to
the count for $xy$. For $b=1$ we have $c=2$ and even the whole set $(B\cup C)\setminus\{x\}$ contributes
at most three. The other end contributes at most nine, giving $\rho(xy)<0$.

{It follows that} $b=2$ and $c=0$. Every $x\in B$ has at least three neighbors in $S$. Otherwise
$\sigma(x)\le6$ and some selected neighbor $y$ lies in $A$. Since $\sigma(y)\le11$, we obtain
$\rho(xy)\le6+11-2-3-13<0$. At most two edges leave $S$, so at most $2|S|+1=21$ edges
meet $S$. For a selected edge within $A$ every conflicting edge meets $S$, giving loss at least
four. There are at least $14-2b=10$ such edges, so $L\ge40$.
\end{proof}

Throughout the next three lemmas, assume that $r=3$ and $k=13$. By Lemmas~\ref{lem:9}, \ref{lem:10}
and~\ref{lem:12}, we may assume that $N(v)$ is independent and $\sigma(v)=13-f_v\ge10$ for every $v\in A$.
Since $p(x)\le3$ for every $x\in V(G)$, each vertex of $A$ has at least two neighbors in $A$ and all
its neighbors belong to $S$. {If} a vertex of $A$ has exactly two neighbors in $A$, then
its other two neighbors belong to $B$. {It follows that} $G[A]$ is triangle-free with minimum degree at
least two. Since $3a+2b+c=26$, we obtain $4\le a\le8$. Let $E_A$, $E_C$ and $E_{AC}$ denote the
numbers of edges within $A$, within $C$ and between $A$ and $C$, respectively. For $X\in\{B,C\}$,
let $D_X$ denote the number of edges joining $X$ to $V(G)\setminus S$. Summing $\rho(e)$ over all selected
edges yields
\[
\begin{aligned}
 L\ge\sum_{e\in Q}\rho(e)&=2\sum_{xy\in E(G[S])}p(x)p(y)-\sum_{x\in S}p(x)^2-156\\
 &=5a-7c+2(E_A+E_C-E_{AC})-4D_B.
\end{aligned}
\]
To verify the second equality, write $p(x)=2+\eta(x)$ for $x\in S$, where $\eta(x)$ takes the values
$1$, $0$ and $-1$ on $A$, $B$ and $C$, respectively. Since all neighbors of vertices in $A$ belong to $S$,
we have
\[
 2|E(G[S])|=4|S|-D_B-D_C,\qquad \sum_{x\in S}d_{G[S]}(x)\eta(x)=4(a-c)+D_C.
\]
The desired equality follows by expanding the products and using $2|S|=26-a+c$.

We further show that $D_B\le b$ whenever $a\le7$. Suppose otherwise. Since every vertex of $B$
is incident with exactly two selected edges, some vertex $z\in B$ has exactly two neighbors $x,y$
in $S$, with $zx,zy\in Q$. Consequently, $0\le\rho(zx)=p(y)+\sum_{u\in N(x)\setminus\{z\}}p(u)-12\le3+9-12=0$.
{This gives} $\rho(zx)=0$, $y\in A$ and $N(x)\setminus\{z\}\subseteq A$. By symmetry, $\rho(zy)=0$, $x\in A$ and
$N(y)\setminus\{z\}\subseteq A$.

Since $x\in A$ and $N(x)$ is independent, we have $xy\notin E(G)$. Suppose that $x$ and $y$ have a
common neighbor $u\in A$. Then $uy\in E(G[Z(zx)])$, {so} $\rho(zx)=0$ implies that $uy\notin Q$.
Similarly, $\rho(zy)=0$ implies that $ux\notin Q$. This contradicts $p(u)=3$, since $d_G(u)=4$.
Therefore, the sets $N(x)\setminus\{z\}$ and $N(y)\setminus\{z\}$ are disjoint three-element subsets of $A\setminus\{x,y\}$.
It follows that $a\ge8$, a contradiction.

\begin{lemma}\label{lem:14}
If $a\ge6$, then $L\ge22$.
\end{lemma}
\begin{proof}
Each edge $e$ of $P[A]$ has $\ell(e)\ge\rho(e)\ge20-6-12=2$. If $a=8$, there are at least
$3a-13=11$ such edges. If $a=7$ and $b\le1$, the minimum degree in $G[A]$ is at least
three. As in Lemma~\ref{lem:11}, this forces $K_{3,4}$, which admits no internal selected edge. If $a=7$
and $b\ge2$, then $b=2$, $c=1$. Here $E_A\ge7$ and $E_{AC}\le4$, so the preceding identity gives
$L\ge35-7+2(7-4)-8=26$.

Suppose $a=6$. For $c=0$ we have $b=4$ and $L\ge30+12-16=26$. We may assume
$c\ge2$ and $b\le3$. The vertices of degree two in $G[A]$ are independent, since two adjacent
ones would need four distinct neighbors in $B$. If there are $h$ such vertices and $E_A\le7$, then
$2E_A\ge18-h$ gives $h\ge4$. Independence gives $E_A\ge2h\ge8$, a contradiction. {So} $E_A\ge8$.
Also $G[A]$ is bipartite, since a shortest odd cycle would be a chordless $5$-cycle and the last
vertex would have at most two neighbors on it.

If $G[A]=K_{3,3}$, at least six edges in it are selected, each with loss at least four. If
$G[A]=K_{2,4}$, each of its four vertices of degree two has two neighbors in $B$. For $z\in B$,
let $n_z$ be the number of these four adjacent to $z$. We have $\sum n_z=8$. At each of the four
vertices choose a selected edge within $A$. It already lies on three $4$-cycles, and each neighbor
$z$ in $B$ gives $n_z-1$ more through the other vertices adjacent to $z$. {This gives} $\sum n_z(n_z-1)\le4$,
impossible since $b\le3$ and $\sum n_z=8$.

It remains that $G[A]$ is $K_{3,3}$ with one edge $xy$ missing. The existence of a vertex of
degree two gives $(b,c)=(2,4)$ or $(3,2)$. Write the sides as $\{x\}\cup U$ and $\{y\}\cup V$, where
$U=\{u_1,u_2\}$ and $V=\{v_1,v_2\}$. Let $g,\alpha,\beta$ count selected edges between $U$ and $V$, from $y$
to $U$ and from $x$ to $V$, respectively. Every vertex in $U\cup V$ is incident with a selected edge
between $U$ and $V${, so} $g\ge2$ and $1\le\alpha,\beta\le2$.

Call neighbors outside $A$ external and let $X,Y\subseteq B$ be the pairs of external neighbors of
$x,y$, respectively. Every member of $U\cup V$ has just one external neighbor. Adjacent vertices
of $A$ cannot share one. Each edge between $U$ and $V$ lies on three $4$-cycles within $A$, and
each edge from $x$ or $y$ into $A$ lies on two. For $u\in U$, if its external neighbor also meets $x$ or
the other vertex of $U$, each such contact gives an extra $4$-cycle through every edge from $u$
to $V$. Both contacts cannot occur, since $u$ has a selected edge to $V$. The same holds on
the other side. An edge between $U$ and $V$ receiving an extra cycle at each end cannot be
selected, since these two cycles are distinct.

Suppose first that the vertices in $U$ share an external neighbor $z$, interchanging sides if
needed. Then $z\notin X\cup Y$. Each vertex of $V$ must have a selected edge to $U$, so its external
neighbor cannot also meet another vertex on its side. These two external neighbors are
distinct and lie outside $X\cup Y\cup\{z\}$. {It follows that} $X=Y$, immediately if $b=2$ and by $b+c=5$ if
$b=3$. Every selected edge between $U$ and $V$ has loss at least four. Those from $y$ to $U$ have
loss at least three due to $z$. The $6-g-\alpha$ selected edges from $U$ to $z$ each lie on at least
three $4$-cycles since the vertices in $U$ share three neighbors in $A$. The $6-\alpha-\beta$ selected
edges from $x,y$ to $X=Y$ lie on a further $4$-cycle. Consequently
\[
 L\ge4g+3\alpha+2\beta+3(6-g-\alpha)+(6-\alpha-\beta)=24+g+\beta-\alpha\ge25.
\]
We are left with four distinct external neighbors of $U\cup V$. If $X=Y$, they all lie outside
$X$, forcing $b=2$, $c=4$ and making them precisely the vertices of $C$. No selected edge can
have both ends in $B\cup C$. Indeed, the neighbors in $A$ of its ends would have to cover every
edge of $P[A]$. Two vertices of $B$ see only $x,y$. One vertex each from $B$ and $C$ cannot cover
the selected edges between $U$ and $V$, which meet all four vertices. Two vertices of $C$ see at
most two vertices of $A$. If these are on the same side, the third vertex on that side still has
an internal selected edge. If on opposite sides, a remaining vertex in $U\cup V$ has at least two
internal selected edges and at most one goes to the specified opposite vertex.

{So} all selected edges at $B\cup C$ go to $A$. Both vertices of $B$ select both edges to $x,y$,
and every vertex of $C$ selects its unique edge to $A$. For a selected edge from $U$ to $C$ to
conflict with both selected edges from $x$ to $B$, its end in $C$ must meet both vertices of $B$.
The same follows for $V$ using $y$. Each vertex of $B$ would have at least six neighbors.

Finally, if $X\ne Y$, then $b=3$, $c=2$ and $|X\cup Y|=3$. At least two of the four distinct
external neighbors of $U\cup V$ lie in $X\cup Y$. Only the vertex $z$ of $X\setminus Y$ can meet $U$, and
only the vertex $w$ of $Y\setminus X$ can meet $V$. Relabel so that $zu_1,wv_1$ are edges. The edge
$u_1v_1$ is unselected by the extra cycles at its two ends. All six other edges at $u_1,v_1$ are
therefore selected. The edges $u_1v_2,u_2v_1$ each lose at least four, $u_1y,v_1x$ each lose at least
three by the extra cycles {$u_1v_1wyu_1$ and $v_1u_1zxv_1$}, respectively, and $u_1z,v_1w$ each lose at least two.
This gives eighteen. If $u_2v_2$ is unselected, both $u_2y,v_2x$ are selected and give at least two
each. Otherwise we have at least twenty-one, and $x$ selects at least one of $xz,xv_2$. Either
lies on two $4$-cycles, the former through $u_1$ and the two vertices of $V$. This completes the
proof.
\end{proof}

We next consider the smallest possible value of $a$. Here a count of the available incidences
outside $A$ places strong restrictions on $P$.

\begin{lemma}\label{lem:15}
If $a=4$, then $L\ge22$.
\end{lemma}
\begin{proof}
The graph $G[A]$ is a $4$-cycle with sides $U=\{u_0,u_1\}$ and $V=\{v_0,v_1\}$. Each vertex
in $A$ has two more neighbors, both in $B$. Call selected edges within $A$ internal edges, those
joining $A$ to $B$ spokes and those disjoint from $A$ external edges. The internal edges are
obtained by deleting a matching from the cycle. If there are $e$ of them, then $2\le e\le4$,
there are $6-e$ spokes from each side and $e+1$ external edges.

Regard the neighbors in $A$ of a vertex outside $A$ as its labels. All its labels lie on one side
by the independence of neighborhoods at $A$. Call a vertex with one label a single and one
with two labels a double. Let $d_U,d_V$ count the doubles on each side and put $d=d_U+d_V$.
There are $8-2d$ singles. Since $2b+c=14$ and all labeled vertices belong to $B$, the unlabeled
vertices of $S{\setminus A}$ have $2d-2$ selected incidences in total. In particular $d\ge1$. The labels on the
ends of an external edge must cover all internal edges, including a perfect matching. {So}
every selected edge at an unlabeled vertex goes to a double. Of the $2d$ selected incidences
at doubles, exactly two remain for spokes and external edges with both ends labeled.

Each internal edge has loss at least $1+d$ from the cycle and one further $4$-cycle per
double. {It follows that} $d\le3$. A spoke to a double on side $U$ has loss at least $2+(d_U-1)$ from the
edges joining its other label to $V$ and to the other doubles on side $U$. The same holds on
side $V$. Additional contributions arise from edges $zw$ between labeled vertices on opposite
sides. For labels $u$ of $z$ and $v$ of $w$, the edge $zw$ contributes to the loss of $uv$ if selected,
and $wv$ contributes to that of $uz$ if selected. These contributions are distinct for each fixed
selected edge and are additional to the preceding counts.

Two singles on the same side with different labels must be adjacent if both their spokes
are selected. If the edge between the singles is selected, each spoke on the other side must
have its outer endpoint adjacent to at least one of them. Vertices with a common label
cannot be adjacent since the label would lie in a triangle.

First suppose $d_U=2$, allowing an exchange of sides. All $6-e$ spokes on side $U$ end at
doubles, so $6-e\le2$ and $e=4$. Both remaining incidences at doubles are used. Counting
the internal edges and the spokes on side $U$ gives $L\ge4(1+d)+6$, enough if $d=3$. If $d=2$,
side $V$ has two singles per label. After the two spokes on this side are accounted for, the
other six incidences of the four singles must form three edges between the two pairs. These
form a path. For its middle edge the edges joining both endpoints of the path to their labels
contribute to the loss. For each end edge one such contribution arises from the vertex two
steps along the path. This adds four, giving $L\ge22$.

Suppose next that $d_U=d_V=1$. Denote the doubles by $D_U,D_V$ and the singles by $x_i,y_i$
with labels $u_i,v_i$, respectively. There are at most $4+2=6$ spokes, so $e\ge3$.

When $e=3$, each side has three spokes, two to singles and one to its double. The
other incidence at each double is taken by an unlabeled vertex, and the singles must be
paired by two external edges. If $u_0v_0$ is missing, only $x_1y_1$ among pairs on opposite sides
has labels covering all three internal edges. {Therefore} $x_0x_1$ and $y_0y_1$ are both selected. Each
of the six spokes must have its outer endpoint adjacent to a single on the opposite side,
adding one to its loss. Each double must meet an opposite single, adding at least two units
in total to the internal edges. The four singles each meet an opposite single, giving at
least two further connections, at most one corresponding to the missing $u_0v_0$. We obtain
$L\ge3\cdot3+2\cdot2+6+3=22$.

When $e=4$, each internal edge can lose at most one more unit beyond $1+d=3$. Each
connection between labeled vertices on opposite sides uses as many units as the product of
their label counts. Only four units are available in total. Besides the two edges to unlabeled
vertices, three external edges remain. Two opposite singles cannot cover the cycle, and the
doubles have at most two incidences left{, so} at least one of $x_0x_1,y_0y_1$ is selected, say
$x_0x_1$.

If $y_0y_1$ is unselected, the other two external edges must each join a double to an opposite
single. They use all four units and leave no spoke at a double. Both spokes from $V$ {therefore} end
at singles, which must also meet $\{x_0,x_1\}$, a contradiction. If both $x_0x_1,y_0y_1$ are selected,
they require a connection between them. The third external edge cannot be $D_UD_V$ since
it alone would use four units. Up to symmetry let it be $D_Uy_i$. Then $y_i$ has both selected
incidences accounted for, so $v_iD_V$ must be selected. {So} $D_V$ also meets $\{x_0,x_1\}$. The
required $1+2+2=5$ units exceed four.

We may now assume that there is just one double $D$, on side $U$. Write $x_0,x_1$ for the
singles on that side and $Y_i$ for the pair of singles with label $v_i$. We have $b=7$, $c=0$ and no
unlabeled vertex in $S{\setminus A}$.

If $e=2$, all eight possible spokes are selected. All edges between $Y_0$ and $Y_1$ are present.
For each spoke from $v_i$, the two edges from the other member of $Y_i$ to $Y_{1-i}$ count toward its
loss. Together with the two spokes to $D$ and the internal edges this gives $8+4+4=16$.
The three external edges form a perfect matching on the singles. If $x_0x_1$ is selected, the
other two edges are between $Y_0$ and $Y_1$. Each loses at least three from the edge between
the remaining two members of $Y_0\cup Y_1$ and their edges to their labels. Otherwise each $x_i$ is
matched across the two sides. Each of these matching edges forms a $4$-cycle with the two
corresponding spokes and an edge of $G[A]$, adding one for the matching edge and one for
each spoke. Either way this adds at least six.

For $e\ge3$ we claim that $P$ is connected. The graph $P[A]$ is connected and any other
component would be a cycle on vertices of $B$. For $e=3$, at most two of the six spokes meet
$D$, so at least five vertices of $B$ meet $P[A]$, leaving too few for a cycle. For $e=4$, each $x_i$
can have an external edge only to $x_{1-i}$. It cannot meet $D$, and its label with a label in $V$
does not cover the cycle{, so} $x_0x_1$ and both spokes to its ends are selected, and $D$ has
no spoke. One member of each $Y_i$ receives a spoke. Only $D$ and the two remaining singles
could form another component. If they form a triangle, a selected edge from $D$ to one of
these singles has a common neighbor as well as two edges in its set $Z$ from $U$ to the label of
that single. This violates the loss bound.

Recall that every vertex of $B$ has at least three neighbors in $S$ by the argument preceding
Lemma~\ref{lem:14}. A single $z$ with just three has $\sigma(z)-p(z)=3+2+2-2=5$, and every
$w\in S\setminus\{D\}$ has $\sigma(w)-p(w)\le7${, so} a selected edge at $z$ not going to $D$ has $\rho=0$. By
connectedness and the indicator argument preceding Lemma~\ref{lem:11}, both selected edges at $z$
cannot have $\rho=0$. {Therefore} $zD$ is selected. There are at most two such singles, so $D_B\le3$
including the possible contribution of $D$. The edge cut of $S$ has even size by regularity,
{so} $D_B\le2$. The sum identity gives $\sum_{f\in Q}\rho(f)=28-4D_B\ge20$. Every internal
edge {$f$} has $\rho{(f)}=2$. Its loss already includes two from the cycle and $D$.
{Let $c(f)$ count the edges between vertices outside $A$ whose labels include opposite ends
of $f$, one at each vertex. Each gives a further $4$-cycle through $f$, so
$\ell(f)\ge\rho(f)+c(f)$. Summing gives
$L\ge\sum_{f\in Q}\rho(f)+\sum_{f\in Q\cap E(G[A])}c(f)$.} It suffices to find two
additional contributions from connections between opposite labeled vertices.

For $e=4$, both selected edges at $D$ go to singles on side $V$, each giving two contributions.
For $e=3$, suppose $u_0v_0$ is missing. Then $u_0x_0$ is selected and the other selected edge at
$x_0$ must be $x_0x_1$, since $u_0$ with either label in $V$ cannot cover the three internal edges. To
conflict with a spoke from $v_1$, this edge requires a connection to $Y_1$, giving one contribution.
Also $D$ meets a single on side $V$. This is immediate if it has an external edge. Otherwise
both spokes to $D$ are selected. Of the three external edges besides $x_0x_1$, at most one can
meet $x_1$ and none can meet $x_0$, so some edge joins $Y_0$ to $Y_1$. A spoke to $D$ must conflict with
that edge, forcing the desired connection. It gives at least one more contribution. {This proves}
$L\ge22$.
\end{proof}

For the last value of $a$, there are two possibilities for $G[A]$. In both, we count $4$-cycles
through selected edges meeting $A$. None of these edges is in a triangle.

\begin{lemma}\label{lem:16}
If $a=5$, then $L\ge22$.
\end{lemma}
\begin{proof}
We have $2b+c=11$. The graph $G[A]$ is either a $5$-cycle or $K_{2,3}$. Indeed, a shortest
odd cycle would be a chordless $5$-cycle, and in the bipartite case the minimum degree forces
the complete bipartite graph with sides of orders two and three. As before, let $e$ be the
number of internal selected edges. They are obtained from $G[A]$ by deleting a matching.
There are $q=15-2e$ spokes.

First let $G[A]$ be a cycle with vertices indexed modulo five. Its ten incidences with $B$
require at least five vertices of $B$, as each meets an independent set of at most two cycle
vertices. {It follows that} $b=5$, $c=1$, and each member of $B$ meets two nonconsecutive vertices. If
$n_i$ counts the vertices with cycle neighbors $i-1,i+1$, then $n_{i-1}+n_{i+1}=2$ for every $i$.
Going around the odd cycle gives $n_i=1$. Call the corresponding vertex $z_i$. If $e=5$, the
selected edge at the unique vertex of $C$ is disjoint from $A$ and its ends together see at most
two cycle vertices, which cannot cover the cycle{, so} $e=3$ or $4$.

Each internal edge lies on two $4$-cycles formed by extending a two-edge segment of
the cycle through the appropriate $z_i$. Each spoke lies on at least one such cycle, giving
$2e+q=15$ units. Partition the ten possible spokes into five pairs, pair $i$ joining $i$ to $z_{i-1}$
and $i+2$ to $z_{i+3}$. When both are selected, their conflict forces $z_{i-1}z_{i+3}$ since the two cycle
vertices are nonadjacent and neither meets the other outer endpoint. These five possible
connections are distinct.

Such a connection gives each of the two spokes an extra $4$-cycle. For instance, the first
returns to $i$ through $z_{i+3}$ and $i-1$. Three cycle edges join the two sets of cycle neighbors of
$z_{i-1}$ and $z_{i+3}$. At least $e-2$ of these are selected, and each receives another $4$-cycle from
this connection. These extra cycles are distinct for each selected edge. At least $q-5$ pairs
are fully selected, whence $L\ge15+e(q-5)=15+e(10-2e)\ge23$.

Now let $G[A]=K_{2,3}$ with sides $U=\{u_1,u_2\}$ and $V=\{v_1,v_2,v_3\}$. Each vertex of $U$ has
one neighbor outside $A$. Put $\varepsilon=1$ if these neighbors coincide and $\varepsilon=0$ otherwise. Each
vertex of $V$ has two neighbors in $B$, neither adjacent to $U$. Write $e_i\in\{1,2\}$ for the number
of internal selected edges incident with $v_i$. Then $e=\sum_i e_i\in\{4,5,6\}$, and there are $6-e$
spokes from $U$ and $9-e$ from $V$.

Every internal edge lies on two $4$-cycles in $K_{2,3}$. If $\varepsilon=1$, each receives another through
the common neighbor of $U$ outside $A$, and every spoke from $U$ lies on at least three $4$-cycles.
If a vertex outside $A$ meets all three members of $V$, it gives each internal edge two further
cycles. For every $i$ with $e_i=1$, the spoke from $v_i$ to this vertex is selected and lies on at
least four $4$-cycles, one for each choice of a member of $U$ and another member of $V$. {So}
$L\ge4e+4(6-e)=24$.

It remains that each neighbor of $V$ outside $A$ meets one or two vertices in $V$. Again call
these singles and doubles, respectively. Let $d$ count the doubles, let $r_i$ count those meeting $v_i$,
and let $t$ count the spokes from $V$ to doubles. The six incidences use $6-d$ vertices of $B$, so
$1\le d\le3$. Each internal edge at $v_i$ loses at least $2+\varepsilon+r_i$. Each spoke to a double lies on at
least two $4$-cycles, one through each vertex of $U$. {This gives} $L\ge(2+\varepsilon)e+\sum_{i=1}^3r_ie_i+3\varepsilon(6-e)+2t$.
For $d=3$ all $r_i=2$ and $t=9-e$, yielding $L\ge4e+2(9-e)\ge26$. For $d=1$, side $V$ uses
all five vertices of $B$, so both members of $U$ meet the unique vertex of $C$ and $\varepsilon=1$. If the
double meets $v_1,v_2$, we obtain $L\ge18+e_1+e_2+2t$. Either $e_1+e_2=4$ or at least one
spoke to the double is selected, giving the desired bound.

Suppose $d=2$. If both doubles meet $v_1,v_2$, each spoke to a double has another
$4$-cycle through the other double. Putting $s=e_1+e_2$, we have $t=6-s$, so
$L\ge2e+2s+3(6-s)=2e+18-s\ge22$. Otherwise label the doubles $D_2,D_3$ so
that $D_i$ meets $v_1,v_i$, and let $w_i$ be the single at $v_i$ for $i=2,3$. Our bound gives
$L\ge3e+e_1+2t$ and $t\ge7-e$. This suffices for $e=6$. If all four possible spokes to doubles
were selected, the conflict of $v_2D_2$ and $v_3D_3$ would force $D_2D_3$, forming a triangle at $v_1$.
{So} $t\le3$. For $e=5$, $t=3$ the bound also suffices.

The remaining possibilities are $(e,t)=(4,3),(5,2)$. Both spokes to singles are selected,
forcing $w_2w_3$. Take $\{i,j\}=\{2,3\}$. If $v_1D_i$ is selected, its conflict with $v_jw_j$ forces $D_iw_j$,
which counts toward the loss of $v_iw_i$. If $v_iD_i$ is selected, its conflict with $v_jw_j$ again forces
$D_iw_j$, so $w_iw_j$ counts toward the loss of $v_iD_i$. The first contribution is on a previously
uncounted spoke and the second is distinct from the two cycles through $U$.
{If both $v_1D_i$ and $v_iD_i$ are selected, the cycle $v_iD_iw_jw_iv_i$ contributes
once to $\ell(v_iw_i)$ and once to $\ell(v_iD_i)$, two different terms of $L$.} Each of the $t$
spokes therefore gives one extra unit, and $L\ge3e+e_1+3t\ge22$ in both cases.
\end{proof}

We can now combine the estimates for the possible values of $k$ and $r$ and exhibit a clique
attaining equality.

\begin{proof}[Proof of Theorem~\ref{thm:2}]
The empty clique satisfies the inequality trivially. For a nonempty
clique, it suffices to prove $L\ge10k-108$. Lemmas~\ref{lem:2} and~\ref{lem:4} give this bound if $k\le12$ or
$r\le2$, and Lemma~\ref{lem:8} gives it if $r=4$.

Suppose that $k\ge13$ and $r=3$. By Lemmas~\ref{lem:9} and~\ref{lem:10}, we may assume that every
triple vertex has an independent neighborhood and that $k\le15$. Lemmas~\ref{lem:11} and~\ref{lem:13} give
the required bounds for $k=15$ and $k=14$, respectively. For $k=13$, we may assume by
Lemma~\ref{lem:12} that $f_v\le3$ at every triple vertex $v$. Then $\sigma(v)=13-f_v\ge10$, so the number $a$
of triple vertices satisfies $4\le a\le8$. Lemmas~\ref{lem:14}, \ref{lem:15} and~\ref{lem:16} give $L\ge22$ in all these cases.
This proves $\wt_H(Q)\le108$.

For equality, start with $K_{3,3}$ and join each of its six vertices to a distinct new vertex. For
each side of $K_{3,3}$, join the three corresponding new vertices in a triangle. Take two disjoint
copies of this graph and join corresponding new vertices in the two copies by a matching.
The resulting graph $G$ is simple and $4$-regular.

In the first copy, let $Q$ consist of the nine edges of $K_{3,3}$ and the six edges joining original
vertices to new vertices. Two of the latter edges conflict through a triangle if their original
endpoints lie on the same side of $K_{3,3}$, and through an edge of $K_{3,3}$ otherwise. Every original
edge conflicts with all other edges of $Q$. {This makes} $Q$ {a clique} of $H=L(G)^2$.

For each original edge $e$, the only edges in $G[Z(e)]$ are the four edges of the $K_{2,2}$ left after
deleting the ends of $e$ from $K_{3,3}$. For each of the other six selected edges $e$, the only edge in
$G[Z(e)]$ joins the two remaining vertices of the triangle at its new endpoint. The one vertex
of $Z(e)$ in the second copy is isolated in $G[Z(e)]$. No selected edge lies in a triangle. By
Lemma~\ref{lem:1}, the two types of selected edges have losses $4$ and $1$, respectively. Their degrees
in $H$ are therefore $20$ and $23$, and $\wt_H(Q)=9(20-14)+6(23-14)=108$. This proves
sharpness.
\end{proof}

It remains to pass from $4$-regular graphs to graphs of maximum degree at most four. We
do this before applying the coloring criterion, so that all conflicts are computed in a single
$4$-regular graph.

\begin{proof}[Proof of Theorem~\ref{thm:3}]
Let $G$ be a simple graph with $\Delta(G)\le4$. We first embed $G$ in a
$4$-regular simple graph $F$. Take two disjoint copies of the current graph and join the two
copies of each vertex whose degree is less than four. This increases each degree below four
by one and leaves all degrees equal to four unchanged. After at most four rounds we obtain
$F$. Any two edges that conflict in $G$ also conflict in $F$.

Let $H=L(F)^2$. Each edge of $F$ shares an endpoint with six other edges, and through
each of these it can conflict with at most three more edges. {It follows that} $\Delta(H)\le6+6\cdot3=24$.
By Theorem~\ref{thm:2}, every clique $Q$ of $H$ whose vertices have degree at least $20$ in $H$ satisfies
$\sum_{e\in Q}(d_H(e)-14)\le108<109$. Corollary~\ref{cor:1} gives $\chi(H)\le20$. Restricting the
corresponding strong edge-coloring of $F$ to $G$ yields $\sci(G)\le\sci(F)=\chi(H)\le20$.

To prove sharpness, replace each vertex of a $5$-cycle by two independent vertices and each
cycle edge by all four edges between the corresponding pairs. The resulting graph is $4$-regular
and has $20$ edges. Two edges arising from the same cycle edge conflict within a copy of $K_{2,2}$.
For edges arising from consecutive cycle edges, the endpoint of one in the shared pair is
adjacent to the endpoint of the other outside that pair. For two nonconsecutive cycle edges,
a third cycle edge joins an endpoint of one to an endpoint of the other. {It follows that} every two
distinct edges conflict, and the conflict graph is $K_{20}$.
\end{proof}

{
In the last example, every edge conflicts with exactly $19$ other edges. The proof of
Theorem~\ref{thm:2} also gives a sharp bound for the edges of a strong clique that have more conflicts.

\begin{corollary}\label{cor:2}
Let $G$ be a simple graph with $\Delta(G)\le4$. In any strong clique of $G$, at most $15$ edges
each conflict with at least $20$ other edges of $G$. The bound is sharp.
\end{corollary}
\begin{proof}
Let $Q$ consist of the edges in the given strong clique that conflict with at least $20$ other
edges of $G$. The embedding in the proof of Theorem~\ref{thm:3} preserves all these conflicts.
We may therefore work in a $4$-regular graph, selecting just the edges of $Q$.
Suppose that $k=|Q|\ge16$. By Lemma~\ref{lem:2}, we have $r\ge3$.

If $r=3$ and a triple vertex lies in a triangle, the proof of Lemma~\ref{lem:9} gives $k\le12$
when at least two edges of the triangle are selected. Otherwise, in the notation of that proof,
$k\le5+a+x+y\le5+a+(6-a)+4=15$. If no triple vertex lies in a triangle,
Lemma~\ref{lem:10} gives $k\le15$.

We are left with $r=4$. At any center we have $k=4+b+f$. The case $f=4$ in the proof
of Lemma~\ref{lem:5} gives $k\le14$, so $f\le3$ at every center. In the proof of Lemma~\ref{lem:6},
a vertex with four labels gives $b\le10$ and $f\le1$. Two vertices with three labels give
$f\le2$ and $b\le9$ if their label sets agree, or $b\le8$ if they differ. The proof of
Lemma~\ref{lem:7} gives $b\le8$ when every vertex of $B$ has at most two labels.
Each of these bounds gives $k\le15$.

In the remaining case, use the notation of Lemma~\ref{lem:8}. Its proof gives $b\le8$
unless $h=1$. For $h=1$ we need $b\ge9$, so $b=t+2+\alpha+\beta$ forces
$t=3$ and $\alpha=\beta=2$. With two vertices $Y_i$, the proof gives $f\le1$.
With one $Y_i$ and one $Y_o$, the vertices $w_j,w_l$ cannot both carry $i$, and
if just one carries $i$ then $t=2$. Both must therefore carry $o$, which again gives
$f\le1$. Now $k\le4+9+1=14$, a contradiction.

The $15$ edges in the equality example for Theorem~\ref{thm:2} have degrees $20$ and $23$
in the square of the line graph, so they attain the bound.
\end{proof}
}

\section*{Declaration of generative AI use}
During the preparation of this manuscript, the authors used ChatGPT {and Codex} (OpenAI) {to} develop
mathematical arguments, check selected calculations, and improve the clarity and presentation
of the manuscript. The authors take full responsibility for the mathematical correctness,
originality, and integrity of the work.


\begin{thebibliography}{99}
\bibitem{andersen}
L.~D. Andersen, The strong chromatic index of a cubic graph is at most 10, \emph{Discrete
Math.} \textbf{108} (1992), 231--252.

\bibitem{cranston}
D.~W. Cranston, Strong edge-coloring of graphs with maximum degree 4 using 22 colors,
\emph{Discrete Math.} \textbf{306} (2006), 2772--2778.

\bibitem{fj}
J.-L. Fouquet and J.-L. Jolivet, Strong edge-colorings of graphs and applications to
multi{-}$k$-gons, \emph{Ars Combin.} \textbf{16A} (1983), 141--150.

\bibitem{horak}
P. Hor\'ak, The strong chromatic index of graphs with maximum degree four, in
\emph{Contemporary Methods in Graph Theory}, R.~Bodendiek (ed.), B.I.-Wissenschaftsverlag,
Mannheim, 1990{, 399--403}.

\bibitem{hqt}
P. Hor\'ak, H.~Qing and W.~T. Trotter, Induced matchings in cubic graphs, \emph{J. Graph
Theory} \textbf{17} (1993), 151--160.

\bibitem{hsy}
M.~Huang, M.~Santana and G.~Yu, Strong chromatic index of graphs with maximum
degree four, \emph{Electron. J. Combin.} \textbf{25} (2018), no.~3, Paper No.~3.31. \href{https://doi.org/10.37236/7016}{doi:10.37236/7016}.

\bibitem{krs}
A.~V. Kostochka, L.~Rabern and M.~Stiebitz, Graphs with chromatic number close to
maximum degree, \emph{Discrete Math.} \textbf{312} (2012), 1273--1281. \href{https://doi.org/10.1016/j.disc.2011.12.014}{doi:10.1016/j.disc.2011.12.014}.

\bibitem{mr}
M.~Molloy and B.~Reed, A bound on the strong chromatic index of a graph, \emph{J. Combin.
Theory Ser. B} \textbf{69} (1997), 103--109.

\bibitem{wp}
{P.~Wu and Q.~Peng, Proof of the Erd\H{o}s--Ne\v{s}et\v{r}il Conjecture at Maximum Degree Four,
preprint, version 1.2.0, Zenodo (2026). \href{https://doi.org/10.5281/zenodo.25296098}{doi:10.5281/zenodo.25296098}.}
\bibitem{hjk}
{E.~Hurley, R.~de Joannis de Verclos and R.~J. Kang,
\href{https://doi.org/10.19086/aic.2022.7}{An improved procedure for colouring graphs of bounded local density},
\emph{Adv. Comb.} (2022), Paper No.~7.
An earlier version appeared in \emph{Proc. 2021 ACM--SIAM Symposium on Discrete Algorithms},
2021, 135--148.}

\bibitem{glm}
{R.~I. Garcia, B.~Lidick\'y and A.~Methuku,
A proof of the Erd\H{o}s--Ne\v{s}et\v{r}il conjecture for large $\Delta$,
preprint (2026), \href{https://hexagonmath.org/2612.03776v1}{Hexagon 2612.03776v1}.}
\end{thebibliography}
\end{document}